\pdfoutput=1
\documentclass[11pt,a4paper]{article}
\usepackage[T1]{fontenc}
\usepackage[utf8]{inputenc}
\usepackage[english]{babel}
\usepackage{amsmath,amssymb,amsthm}
\usepackage[margin=25mm]{geometry}
\usepackage{booktabs}
\usepackage{tikz}
\usetikzlibrary{arrows.meta,positioning}
\usepackage{pgfplots}
\pgfplotsset{compat=1.18}
\usepackage{array}
\definecolor{ink}{HTML}{15566A}
\definecolor{ochre}{HTML}{C15C21}
\usepackage{hyperref}
\hypersetup{hidelinks}
\newif\ifsubmission\submissiontrue
\newtheorem{theorem}{Theorem}
\newtheorem{lemma}{Lemma}[section]
\numberwithin{equation}{section}
\newcommand{\R}{\mathbb R}
\title{Optimal sampling recovery of functions of mixed smoothness with Freud weights}
\author{}
\date{}
\makeatletter\def\@lbibitem[#1]#2{\@bibitem{#2}}\makeatother
\begin{document}
\maketitle
\begin{center}
  {\large Yevhenii Volynets}\\[4pt]
  {\small National University of Kyiv-Mohyla Academy, Ukraine}
\end{center}
\begin{abstract}
We determine the optimal worst-case error of linear recovery from $n$ point values on the unit ball of a Sobolev space of dominating mixed smoothness $r$ on $\R^d$, where $d\ge2$ and $r$ is a positive integer.
The same product Freud weight multiplies the derivatives in $L_p$ and the error in $L_q$.
Let $\lambda>1$ be the exponent in the univariate factor $\exp(-A|t|^\lambda)$, $A>0$.
For $1\le q\le p<\infty$ with $p>1$, set $\delta=1/q-1/p$ and $\alpha=((\lambda-1)r-\delta)/\lambda$.
If $\alpha>0$, the optimal error has order $n^{-\alpha}(\log n)^{(d-1)(\alpha+\delta)}$.
For $q<p$ we improve both the upper and lower bounds of Dinh D{\~u}ng wherever both results apply. For $q=p$ we attain the known lower bound.
We also remove two restrictions on the algebraic factors of the weight.
Our construction uses the same product of shifted grid indices to select rectangles and to choose the level of Smolyak interpolation on each.
For standard Gaussian measure we confirm two conjectures of Dinh D{\~u}ng and Van Kien Nguyen.
For $p=q=2$ we obtain the missing upper bound of order $n^{-1/2}(\log n)^{(d-1)/2}$ for first mixed derivatives.
For $p=q\ne2$, $1<p<\infty$, we show that the Gaussian sampling widths retain the order $n^{-r/2}(\log n)^{(d-1)r/2}$ for every positive integer $r$.
\end{abstract}

\section{Introduction}

Suppose we can sample a function at $n$ points in $\R^d$. How should we distribute these points between a neighbourhood of the origin and the tails when an exponentially decaying weight controls the derivatives? The same weight in the error norm suppresses the contribution of the tails, yet the class allows the function to grow rapidly there. We must balance these two effects. For mixed smoothness, it also matters how many coordinates of a point are large.

This work grew out of the papers of Dinh D{\~u}ng and Van Kien Nguyen on weighted sampling recovery. The bounds we sharpen are due to Dinh D{\~u}ng~\cite{Dung}. The conjectures we prove were formulated by Dinh D{\~u}ng and Van Kien Nguyen~\cite{DN} and by Dinh D{\~u}ng~\cite{MeasureBased}. Our algorithm follows their method of assembling formulas for the unit cube over integer-shifted cubes that cover $\R^d$~\cite{DN,SamplingMeasure} (Section~\ref{sec:methods}).

For products of Freud weights, Dinh D{\~u}ng~\cite{Dung} obtained the exact order in one dimension. In several dimensions, on the parameter range considered in~\cite{Dung} for $p\ge q$, the upper and lower bounds agree in the power of $n$ but differ in the power of the logarithm. We determine the latter power. Consider the following example.
Let $d=2$ and take the weight $\exp(-|x|^2/4)$. Suppose that after multiplication by the weight, $f,\partial_1 f,\partial_2 f,\partial_1\partial_2 f$ are bounded in $L_4$, and measure the error in $L_2$ with the same multiplier. Write $\rho_n$ for the smallest worst-case error of a linear method using at most $n$ point values on the unit ball. The first line below gives the bounds from~\cite{Dung} and the second gives our result.
\[
\begin{array}{rclcl}
 n^{-3/8}&\lesssim&\rho_n&\lesssim& n^{-3/8}(\log n)^{7/8},\\[2pt]
 &&\rho_n&\asymp&n^{-3/8}(\log n)^{5/8}.
\end{array}
\]
The first lower bound already follows from the one-dimensional case. To obtain the second, we construct functions that are simultaneously large on many disjoint rectangles containing no sampling points. For $q<p$, adding up the contributions of these rectangles yields the stronger lower bound.

The example illustrates a distinction between two regimes. On the common range of our result and the bounds of~\cite{Dung}, the power of $n$ stays the same.
For $q<p$, we reduce the logarithmic exponent in the upper bound by $(d-1)/p$ and raise it in the lower bound from zero to the same sharp value.
For $q=p$, the earlier lower bound is already sharp. Our explicit method reduces the logarithmic exponent in the upper bound by $d-1$, closing the gap.
Theorem~\ref{th:freud} also covers weights excluded by Condition~A of~\cite{Dung} (Section~\ref{sec:main}).

Many related results use both norms with respect to the same probability measure with density $g$. The multipliers are then $g^{1/p}$ and $g^{1/q}$. For $p=q$ the two formulations coincide with multiplier $g^{1/p}$. For $q<p$ the change of multiplier can alter the order of the error even in one dimension. For $1\le q<p<\infty$ and standard Gaussian measure in both norms, the one-dimensional order is $n^{-r}$ by Theorem~5.2 and Proposition~5.4 in the authors' version of~\cite{SHK} (where $p$ and $q$ are interchanged). The same order holds for measures with Freud weight densities~\cite{SamplingMeasure}. By contrast, with the same Gaussian multiplier in both Lebesgue norms, the one-dimensional order found in~\cite{Dung} is
$n^{-(r-1/q+1/p)/2}$.

In several dimensions, for a measure with density $\prod_i\exp(-a|x_i|^\lambda+b)$, Dinh D{\~u}ng~\cite{MeasureBased} determined the order of the sampling widths for $1\le q\le 2<p\le\infty$ by a nonconstructive argument. The same paper gives the order for $p=2$, $1\le q\le2$ and $\lambda=4$ for all positive integers $r$ (Theorem~3.9) and conjectures the order for $p=q=2$, $d\ge2$ and even $\lambda>4$ (Conjecture~3.12). For $p=q=2$, Theorem~\ref{th:freud} establishes the conjectured order for every $\lambda>1$ (Section~\ref{sec:main}). For Gaussian measure, Nguyen~\cite{Nguyen} studied linear and Kolmogorov widths of spaces of fractional mixed smoothness for $2\le p<\infty$, $1\le q<p$.

For $p=q=2$ and standard Gaussian measure, Dinh D{\~u}ng and Van Kien Nguyen~\cite{DN} determined the exact order of recovery for integer smoothness at least two. They conjectured the corresponding rate for smoothness one immediately after (3.26) in arXiv:2207.01155v3. The conjecture appears again after (3.24) in the author's version of~\cite{Survey}.
The nonconstructive passage to function values in~\cite{DN}, based on a theorem from~\cite{DKU}, gives no upper bound at smoothness one (Section~\ref{sec:gaussian}). We obtain this bound by a direct construction. The authors of~\cite{DN} also conjectured that the order of the sampling widths for $p=q=2$ persists for $p=q\ne2$, $1<p<\infty$. Theorem~\ref{th:freud} with $q=p$ gives this order for every positive integer $r$.

\subsection{Relation to earlier methods}\label{sec:methods}

Smolyak's construction~\cite{Smolyak} successively refines one-dimensional approximations. Taking tensor products of the increments and bounding the sum of their levels preserves high resolution along each axis without requiring a full tensor grid. For a survey of sparse grids and their computational complexity, see~\cite{BG}. In our problem, two questions remain once we have chosen a local formula. How do we divide the unbounded domain into regions on which the weight varies by a controlled factor? How far should we refine the approximation in each region under a single sampling budget?

For Freud weights on the line, the optimal sampling methods of~\cite{Spline} are based on interpolation and quasi-interpolation by $B$-splines with equally spaced knots. In several variables, tensor products of differences also arise in hyperbolic cross polynomial approximation~\cite{Cross}. There the underlying one-dimensional operators are de la Vall\'ee Poussin sums of orthogonal polynomial expansions. Computing them requires expansion coefficients. When only function values are available, one must show separately which sampling points suffice to achieve the desired accuracy.

Our algorithm follows the method of Dinh D{\~u}ng and Van Kien Nguyen~\cite{DN}. They assembled a quadrature for the unit cube over integer-shifted cubes covering $\R^d$ by means of a partition of unity. Dinh D{\~u}ng~\cite{SamplingMeasure} extended this method to sampling recovery, with Smolyak algorithms on each cube. In~\cite{Dung}, the sampling points form a step hyperbolic cross in the domain of the function. We keep local Smolyak formulas on a covering of $\R^d$ and change two things: the mesh size decreases as the weight decays, and the level of the local formula varies from cell to cell.

A single quantity, the product $P_J$ of the numbers $1+|j_i|$ over the coordinates of a cell, determines both the boundary of the retained region and the depth of refinement within it. The lower bound explains why these choices fit together. The same product determines how much error can go undetected on a rectangle containing no sampling points. Thus the placement of the test functions in the lower bound suggests how to allocate samples for recovery. With this allocation, the usual sparse grid factor $(1+M)^{d-1}$, where $M$ is the level of the formula, affects only the constant. The logarithmic power comes entirely from counting the retained rectangles (Section~\ref{sec:slope}).

\begin{figure}[htbp]
\centering
\begin{tikzpicture}[font=\footnotesize,
 blk/.style={draw=ink,rounded corners=2pt,align=center,text width=3.05cm,
  minimum height=1.25cm,inner sep=3pt},
 key/.style={blk,draw=ochre,very thick},
 arr/.style={-{Stealth[length=5pt]},ink,thick},
 node distance=6mm and 5mm]
\node[blk] (grid) {Grid $t_j$, partition of unity $\Phi_J$, Sec.~\ref{sec:grid}};
\node[blk,right=of grid] (energy) {Norm localization\\\eqref{eq:energy}, Sec.~\ref{sec:local}};
\node[blk,right=of energy] (local) {Error on one rectangle \eqref{eq:local}, \eqref{eq:omit}};
\node[key,below=of grid] (count) {Rectangle count \eqref{eq:count}, Sec.~\ref{sec:countsub}};
\node[blk,below=of energy] (cost) {Cost and error\\\eqref{eq:cost}, Secs. \ref{sec:costsub}--\ref{sec:slope}};
\node[blk,below=of local] (budget) {Choosing $N$ from the budget,\\Sec.~\ref{sec:budget}};
\node[blk,right=of budget] (thm) {Theorem~\ref{th:freud}};
\node[blk,below=of count] (free) {Node-free rectangles $G_J$};
\node[blk,below=of cost] (lower) {Lower bound,\\Sec.~\ref{sec:lower}};
\draw[arr] (grid)--(energy);
\draw[arr] (energy)--(local);
\draw[arr] (grid)--(count);
\draw[arr] (local)--(cost);
\draw[arr] (count)--(cost);
\draw[arr] (cost)--(budget);
\draw[arr] (budget)--(thm);
\draw[arr] (count)--(free);
\draw[arr] (free)--(lower);
\draw[arr] (lower)-|(thm);
\end{tikzpicture}
\caption{Proof of Theorem~\ref{th:freud}. The top two rows give the upper bound and the bottom row gives the lower bound. In both bounds the logarithmic power enters only through the rectangle count~\eqref{eq:count}.}\label{fig:scheme}
\end{figure}
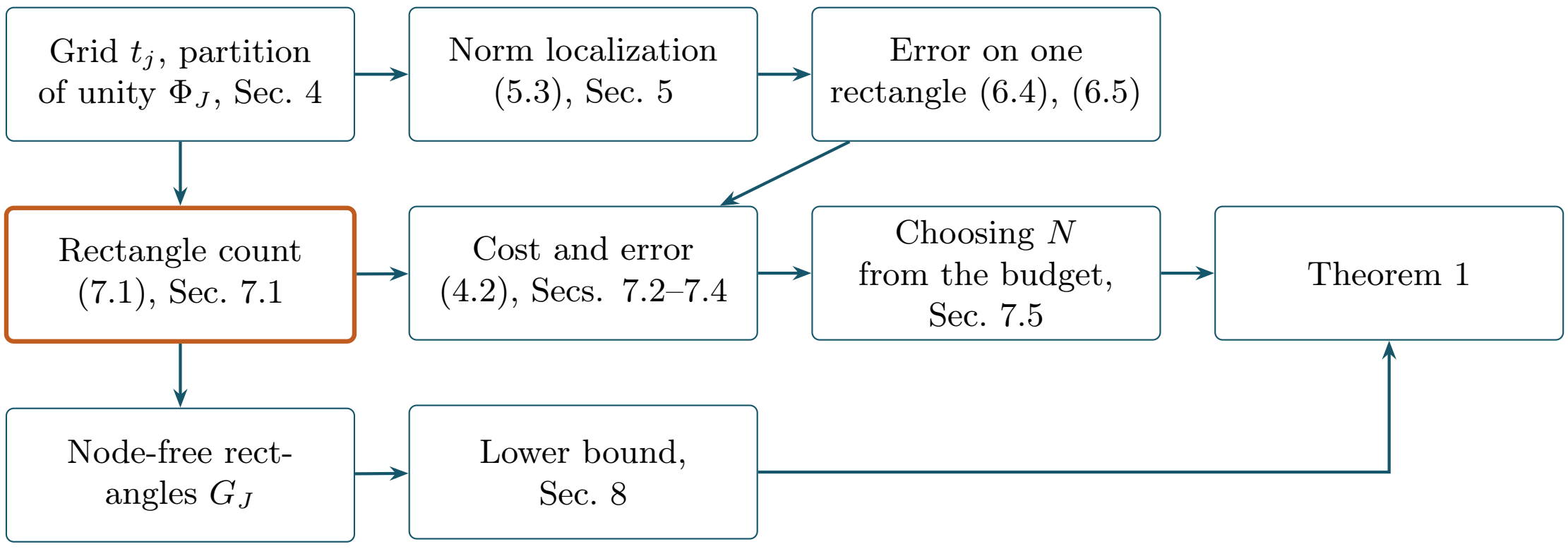

Section~\ref{sec:main} states both results. Section~\ref{sec:idea} uses a two-dimensional example to explain the two exponents in the error bound. Section~\ref{sec:grid} describes the method, and the next three sections estimate its error and sampling cost. Section~\ref{sec:lower} proves optimality. Sections~\ref{sec:gaussian} and~\ref{sec:examples} discuss Gaussian measure and examples of weights. Figure~\ref{fig:scheme} outlines the proof.

\section{Problem and main results}\label{sec:main}

Let $d\ge2$ and $r\ge1$ be integers, $1\le q\le p<\infty$, $p>1$. From the univariate weight
\begin{equation}\label{eq:weight}
 v(t)=|t|^\tau(1+|t|)^\eta\exp(-A|t|^\lambda+b),
 \qquad \lambda>1,\quad A>0,\quad b\in\R,\quad \tau,\eta\ge0
\end{equation}
we form $w(x)=\prod_{i=1}^d v(x_i)$. For $\tau=0$ we take the first factor to be identically one. Set $D=\R$ for $\tau=0$ and $D=\R\setminus\{0\}$ for $\tau>0$, and let $\Omega=D^d$. Let $V$ consist of all functions with finite norm
\begin{equation}\label{eq:norm}
 \|f\|_V^p=\sum_{0\le m\le r}\|w\partial^m f\|_{L_p(\Omega)}^p .
\end{equation}
Throughout, $0\le m\le r$ means $0\le m_i\le r$ for every $i$, $\partial^m$ denotes a weak derivative on $\Omega$, and all integrals are with respect to Lebesgue measure. In particular, the sum includes the function itself. We sample the unique continuous representative on $\Omega$, whose existence follows from Lemma~\ref{lem:cont}.

Let $\mathcal A_n$ consist of operators of the form
\[
 Sf=\sum_{\nu=1}^{n'} f(x^\nu)a_\nu,\qquad
 n'\le n,\quad x^\nu\in\Omega,\quad a_\nu\in C(\Omega),\quad
 wa_\nu\in L_q(\Omega).
\]
We choose the nodes and coefficients before observing any function values. Set
\[
 e(S)=\sup_{\|f\|_V\le1}\|w(f-Sf)\|_{L_q(\Omega)},\qquad
 \rho_n=\inf_{S\in\mathcal A_n}e(S).
\]
The cost is the number of function values requested. Reusing a value at a node incurs no additional cost. The constants implicit in $\lesssim$ and $\asymp$ may depend on all fixed parameters of the class and on $q$, independently of the budget. Write $L(t)=\log(et)$ for $t\ge1$. Define
\begin{equation}\label{eq:power}
 \theta=1-\frac1\lambda,\qquad
 \delta=\frac1q-\frac1p,\qquad
 \beta=\theta(r+\delta),\qquad
 \alpha=\beta-\delta=\frac{(\lambda-1)r-\delta}{\lambda}.
\end{equation}
\begin{theorem}\label{th:freud}
Let $1\le q\le p<\infty$, $p>1$ and $\alpha>0$. For the weight~\eqref{eq:weight} and every $n\ge2$ we have
\begin{equation}\label{eq:result}
 \rho_n\asymp n^{-\alpha} L(n)^{(d-1)\beta}.
\end{equation}
For sufficiently large $n$, the operator $R_N$ in~\eqref{eq:alg} attains the upper bound with $N$ chosen as in Section~\ref{sec:sum}. The order remains the same if we require all the specified weak derivatives to exist on $\R^d$ and keep the nodes in $\Omega$.
\end{theorem}

The assumption $p>1$ enters explicitly when we use Young's inequality to absorb a term in the proof of~\eqref{eq:hardy} (Section~\ref{sec:local}). We also use H\"older's inequality with conjugate exponent $p/(p-1)$ in~\eqref{eq:detail} (Section~\ref{sec:interp}). We do not address the endpoint $p=1$.

Table~\ref{tab:notation} lists these exponents and the main notation used below.

\begin{table}[htbp]
\centering
\small
\renewcommand{\arraystretch}{1.25}
\begin{tabular}{>{$}l<{$}>{$}l<{$}p{5.3cm}lc}
\toprule
\text{Symbol} & \text{Formula} & Meaning & Source & Gaussian case\\
\midrule
\theta & 1-1/\lambda & mesh size $h_i\asymp(1+|j_i|)^{-\theta}$ & \eqref{eq:power} & $1/2$\\
\delta & 1/q-1/p & gap between reciprocal exponents & \eqref{eq:power} & $0$\\
\beta & \theta(r+\delta) & one rectangle contributes at order $P_J^{-\beta}$ & \eqref{eq:power} & $1/2$\\
\alpha & \beta-\delta & decay exponent of $n$ in~\eqref{eq:result} & \eqref{eq:power} & $1/2$\\
L(t) & \log(et) & logarithmic factor, $t\ge1$ & Sec.~\ref{sec:main} & \\
t_j & (1+j)^{1/\lambda}-1 & grid vertices, $t_{-j}=-t_j$ & Sec.~\ref{sec:grid} & $\sqrt{1+j}-1$\\
P_J & \prod_i(1+|j_i|) & index product, used to select rectangles $Q_J$ & Sec.~\ref{sec:grid} & \\
N & & cutoff $P_J\le N$ & \eqref{eq:alg} & \\
c & (1+\theta)/2 & refinement rate & \eqref{eq:alg} & $3/4$\\
M_J & \lceil c\log_2(N/P_J)\rceil & Smolyak level on $Q_J$ & \eqref{eq:alg} & \\
H(t) & (1+|t|)^{\lambda-1} & comparable to the reciprocal mesh size on each interval & Sec.~\ref{sec:local} & $1+|t|$\\
E_J & E_{J,Q_J} & local norm of $f$ on $Q_J$ with factors $h_i^{m_i-r}$; $\sum_J E_J^p\lesssim\|f\|_V^p$ & \eqref{eq:energy} & \\
\kappa & & layer index $2^\kappa\le N/P_J<2^{\kappa+1}$ & Sec.~\ref{sec:costsub} & \\
\bottomrule
\end{tabular}
\caption{Main notation. The last column refers to Theorem~\ref{th:gauss} with $p=q=2$, $r=1$, $\lambda=2$, $\tau=\eta=0$.}\label{tab:notation}
\end{table}

The bounds obtained in~\cite{Dung} under additional restrictions on the weight appear alongside earlier results in Table~\ref{tab:compare} after Theorem~\ref{th:gauss}. Condition~A before Lemma~2.1 in version~v4
of~\cite{Dung} requires $\tau+1/p\notin\mathbb Z$ and $-1/p<\tau-\mu/2<1-1/p-\eta$ for some $\mu\ge-1$. Here $\mu$ is the power in the auxiliary weight $|t|^\mu\exp(-2A|t|^\lambda+2b)$ used to construct the orthogonal polynomials in~\cite{Dung}. The interval in the second condition has length $1-\eta$, so the condition cannot hold for $\eta\ge1$. Theorem~\ref{th:freud} removes both restrictions. For $\tau>0$ we distinguish derivatives on $\Omega$ from those on $\R^d$ without assuming that the corresponding spaces coincide. The sign function in Section~\ref{sec:examples} illustrates the difference.

With the parameters of the introductory example ($r=1$, $p=4$, $q=2$, $\lambda=2$, $\tau=\eta=0$), the three bounds share the factor $n^{-3/8}$ in every dimension $d$. The power of $L(n)$ is $5(d-1)/8$ in Theorem~\ref{th:freud}, $7(d-1)/8$ in the upper bound of~\cite{Dung} and $0$ in its lower bound.

Now let $d\gamma_d=(2\pi)^{-d/2}\exp(-|x|^2/2)\,dx$ and $\partial_u=\prod_{i\in u}\partial_{x_i}$ for $u\subset\{1,\ldots,d\}$, with $\partial_\varnothing f=f$.
\begin{theorem}[Conjecture of Dinh D{\~u}ng and Van Kien Nguyen]\label{th:gauss}
For the unit ball in the norm
$\big(\sum_u\|\partial_u f\|_{L_2(\gamma_d)}^2\big)^{1/2}$
the optimal error of recovery in $L_2(\gamma_d)$ from function values satisfies
\begin{equation}\label{eq:gauss}
 \rho_n\asymp n^{-1/2} L(n)^{(d-1)/2},\qquad n\ge2.
\end{equation}
For sufficiently large $n$ the same method~\eqref{eq:alg} attains the upper bound.
\end{theorem}

Theorem~\ref{th:gauss} follows from Theorem~\ref{th:freud}. For $p=q=2$, $r=1$, $\lambda=2$, $A=1/4$, $b=-\frac14\log(2\pi)$, $\tau=\eta=0$ the multiplier $w$ is the square root of the density of $\gamma_d$, so both norms coincide with those in Theorem~\ref{th:gauss}. Here $\delta=0$ and $\alpha=\beta=1/2$. We single out this case because of the conjecture in~\cite{DN} (Section~\ref{sec:gaussian}).
Likewise, for $q=p$, $\lambda=2$, $A=1/(2p)$, $b=-\log(2\pi)/(2p)$, $\tau=\eta=0$, Theorem~\ref{th:freud} applies to the spaces $W^r_p(\R^d,\gamma)$ of~\cite{DN} and gives $\rho_n\asymp n^{-r/2}L(n)^{(d-1)r/2}$.
The sampling width in~\cite{DN} is the infimum of the errors of operators of the same form as those in $\mathcal A_n$, with coefficients $a_\nu$ in $L_p(\R^d,\gamma)$ that need not be continuous. The lower bound in Section~\ref{sec:lower} uses no properties of the coefficients $a_\nu$, so the sampling widths have the same order.
Similarly, consider the measure with density $\prod_i\exp(-a|x_i|^\lambda+b')$, $a>0$, from~\cite{MeasureBased}. For $q=p=2$, $A=a/2$, $b=b'/2$, $\tau=\eta=0$ the multiplier $w$ is the square root of the density, and Theorem~\ref{th:freud} gives sampling widths of order $n^{-\theta r}L(n)^{(d-1)\theta r}$. This proves the rate in Conjecture~3.12 of~\cite{MeasureBased} for every $\lambda>1$.

\begin{table}[htbp]
\centering
\footnotesize
\renewcommand{\arraystretch}{1.3}
\setlength{\tabcolsep}{2.8pt}
\begin{tabular}{p{2.6cm}p{1.2cm}p{2.9cm}lp{2.15cm}p{1.5cm}p{1.15cm}}
\toprule
Source & Weight or measure & Parameters & Power of $n$ & Power of $L(n)$ upper bound & Power of $L(n)$ lower bound & Explicit method\\
\midrule
\cite{Dung}, $q<p$ & weight $w$ & $1\le q<p<\infty$, \mbox{$\alpha>0$}, Condition~A & $n^{-\alpha}$ & $(d-1)(\alpha+1/q)$ & $0$ & yes\\
\cite{Dung}, $q=p$ & weight $w$ & $1<p=q<\infty$, Condition~A & $n^{-\alpha}$ & $(d-1)(\alpha+1)$ & $(d-1)\alpha$ & yes\\
Theorem~\ref{th:freud} & weight $w$ & $1\le q\le p<\infty$, $p>1$, $\alpha>0$ & $n^{-\alpha}$ & \multicolumn{2}{p{3.9cm}}{sharp: $(d-1)\beta$} & yes\\
\midrule
\cite{DN}, Corollary~3.6, (3.26) & measure $\gamma$ & $p=q=2$, $r\ge2$ & $n^{-r/2}$ & \multicolumn{2}{p{3.9cm}}{sharp: $(d-1)r/2$} & no\\
\cite{DN}, conjecture after~(3.26) & measure $\gamma$ & $p=q=2$, $r=1$ & $n^{-1/2}$ & conjectured: $(d-1)/2$ & $(d-1)/2$ & ---\\
Theorem~\ref{th:gauss} & measure $\gamma_d$ & $p=q=2$, $r=1$ & $n^{-1/2}$ & \multicolumn{2}{p{3.9cm}}{sharp: $(d-1)/2$} & yes\\
\midrule
\cite{MeasureBased}, Theorem~3.9 & measure $\nu$ & $p=2$, $1\le q\le2$, $\lambda=4$ & $n^{-3r/4}$ & \multicolumn{2}{p{3.9cm}}{sharp: $3(d-1)r/4$} & no\\
\cite{MeasureBased}, Conjecture~3.12 & measure $\nu$ & $p=q=2$, $d\ge2$, even $\lambda>4$ & $n^{-\theta r}$ & conjectured: $(d-1)\theta r$ & --- & ---\\
\cite{SHK}, Theorem~5.2, Proposition~5.4 & measure $\gamma$ & $d=1$, $1\le q<p<\infty$ & $n^{-r}$ & \multicolumn{2}{p{3.9cm}}{sharp order} & yes\\
\cite{Nguyen} & measure $\gamma$ & $2\le p<\infty$, $1\le q<p$, fractional smoothness $s$; linear and Kolmogorov widths & $n^{-s}$ & \multicolumn{2}{p{3.9cm}}{sharp: $(d-1)(s+1/2-1/p)$} & ---\\
\bottomrule
\end{tabular}
\caption{Comparison with earlier results on sampling recovery and widths. The weight $w$ in~\eqref{eq:weight} multiplies the function in both norms. In the rows for measures both norms use the same measure. Here $\gamma$ denotes standard Gaussian measure and $\nu$ has density $\prod_i\exp(-a|x_i|^\lambda+b')$. The bounds for~\cite{Dung} are from (1.10)--(1.11) of version~v4, with $q=p$ giving $\alpha=\theta r$. For $q=p$ these bounds appear in terms of the measure $\nu$ in (1.11) of~\cite{SamplingMeasure}. Numbering for~\cite{DN} follows arXiv:2207.01155v3. The lower bound in the conjecture row follows from (3.25) there (Section~\ref{sec:gaussian}).
For~\cite{SHK} we interchange $p$ and $q$ relative to the source. A dash indicates information omitted from the table.}\label{tab:compare}
\end{table}

We prove Theorem~\ref{th:freud} in Sections~\ref{sec:grid}--\ref{sec:lower}. We first use an example to explain the exponents in~\eqref{eq:power}.

\section{Where the recovery rate comes from}\label{sec:idea}

Return to the introductory example. How can the logarithm acquire the power $5/8$ when the one-dimensional estimate contains no logarithm at all? We need only count how many regions can escape observation and estimate their combined error. Here we explain the choice of scales. Sections~\ref{sec:sum} and~\ref{sec:lower} give the rigorous count and construct the test functions.

\subsection{Two scales on the line}

For the Gaussian multiplier $v(t)=\exp(-t^2/4)$, the ratio of its values at $t$ and $t+h$ for $t,h\ge0$ is $\exp((2th+h^2)/4)$. Thus for large $t$ the longest intervals on which the weight stays comparable to a constant have length of order $1/t$. We choose the vertices so that $(1+t)^2$ increases by one between successive vertices. The $j$th vertex then lies at distance of order $\sqrt j$ from zero, and the adjacent mesh interval has length of order $(1+j)^{-1/2}$. This is the first scale. The second is the number of interpolation refinements within a mesh interval, which will decrease with distance from zero.

\subsection{How much error can escape detection?}

For the lower bound we take products of open mesh intervals. These rectangles are pairwise disjoint. The upper bound will require overlapping neighbourhoods of the vertices. Consider one open rectangle with side lengths $h_1,h_2$ away from the zeros of the weight.
Place a smooth function with compact support inside the rectangle. Rescaling the unit square to this rectangle introduces the factor $(h_1h_2)^{-1}$ in the mixed derivative of order one in each variable. Taking the $L_4$ norm contributes $(h_1h_2)^{1/4}$. Thus a weighted amplitude of order $(h_1h_2)^{3/4}$ is compatible with a source norm at most one. The $L_2$ error norm contributes another factor $(h_1h_2)^{1/2}$. A single test function therefore produces an error of order
\[
 (h_1h_2)^{5/4}\asymp
 \big((1+|j_1|)(1+|j_2|)\big)^{-5/8}.
\]
The weight at the centre cancels because the same multiplier enters both norms. Its effect remains in the side lengths.

Set $P_J=(1+|j_1|)(1+|j_2|)$. How many rectangles satisfy $P_J\le Y$? For fixed $u=1+|j_1|$ the number of possible values of $1+|j_2|$ is $\lfloor Y/u\rfloor$. Summing over the first coordinate gives, up to signs,
\[
 \sum_{1\le u\le Y}\lfloor Y/u\rfloor\asymp Y L(Y).
\]
Take $Y$ to be $n/L(n)$ times a sufficiently large constant. The family then contains enough rectangles that any choice of $n$ nodes leaves at least $n$ rectangles empty (Section~\ref{sec:lower}).

Now sum one test function from each of $n$ empty rectangles. To stay in the unit ball we scale the sum by $n^{-1/4}$. Disjoint supports give a factor $n^{1/2}$ in the error norm. Since $P_J\le Y$, each contribution is at least a constant times $Y^{-5/8}$. This yields a lower bound of order
\[
 \underbrace{n^{1/2-1/4}}_{\text{combined contribution}}
 \underbrace{(n/L(n))^{-5/8}}_{\text{one rectangle at the cutoff}}
 = n^{-3/8}L(n)^{5/8}.
\]
Using a single test function would lose a factor $n^{1/4}$ for the same $Y$.

\subsection{Arbitrary dimension}

In arbitrary dimension the count changes from $Y L(Y)$ to $Y L(Y)^{d-1}$, and one test function at the cutoff contributes an error of order $Y^{-\beta}$. Indeed, each side of length $h_i\asymp(1+|j_i|)^{-\theta}$ contributes a factor $h_i^{r+\delta}$, giving the product $P_J^{-\theta(r+\delta)}=P_J^{-\beta}$. Using $n$ empty rectangles yields $n^\delta Y^{-\beta}$. For $Y\asymp n/L(n)^{d-1}$ this is precisely the order in~\eqref{eq:result}.

\section{The grid and the allocation of samples}\label{sec:grid}

We choose the mesh so that the exponent in the exponential factor varies by a bounded amount on each mesh interval. Set
\[
 t_j=(1+j)^{1/\lambda}-1\quad(j\ge0),\qquad t_{-j}=-t_j.
\]
For $\tau=0$ we use the entire grid. For $\tau>0$ we treat the two half-lines separately, assigning each its own boundary vertex $0$. These are distinct labels with $|j|=0$. We never sample at these vertices.

Let $\varphi_j$ be the continuous piecewise linear function on $D$ that equals one at $t_j$ and zero at every other vertex. At a boundary vertex we use the one-sided limit and set the function equal to zero on the opposite half-line. Intersect the union of the closed mesh intervals adjacent to $t_j$ with $D$ and denote the result by $I_j$. For $\tau>0$ we use only intervals on the half-line corresponding to the label. In particular, on the positive half-line,
\[
 I_{0+}=(0,t_1],\qquad I_1=(0,t_2].
\]
Reflection gives the intervals on the negative half-line. Thus we retain the first mesh interval but exclude its endpoint at zero. For a tuple of labels $J=(j_1,\dots,j_d)$ set
\[
 Q_J=\prod_i I_{j_i},\qquad \Phi_J(x)=\prod_i\varphi_{j_i}(x_i),
 \qquad P_J=\prod_i(1+|j_i|).
\]
The functions $\Phi_J$ are nonnegative and sum to one. The number of rectangles $Q_J$ containing any given point is bounded in terms of $d$ alone.

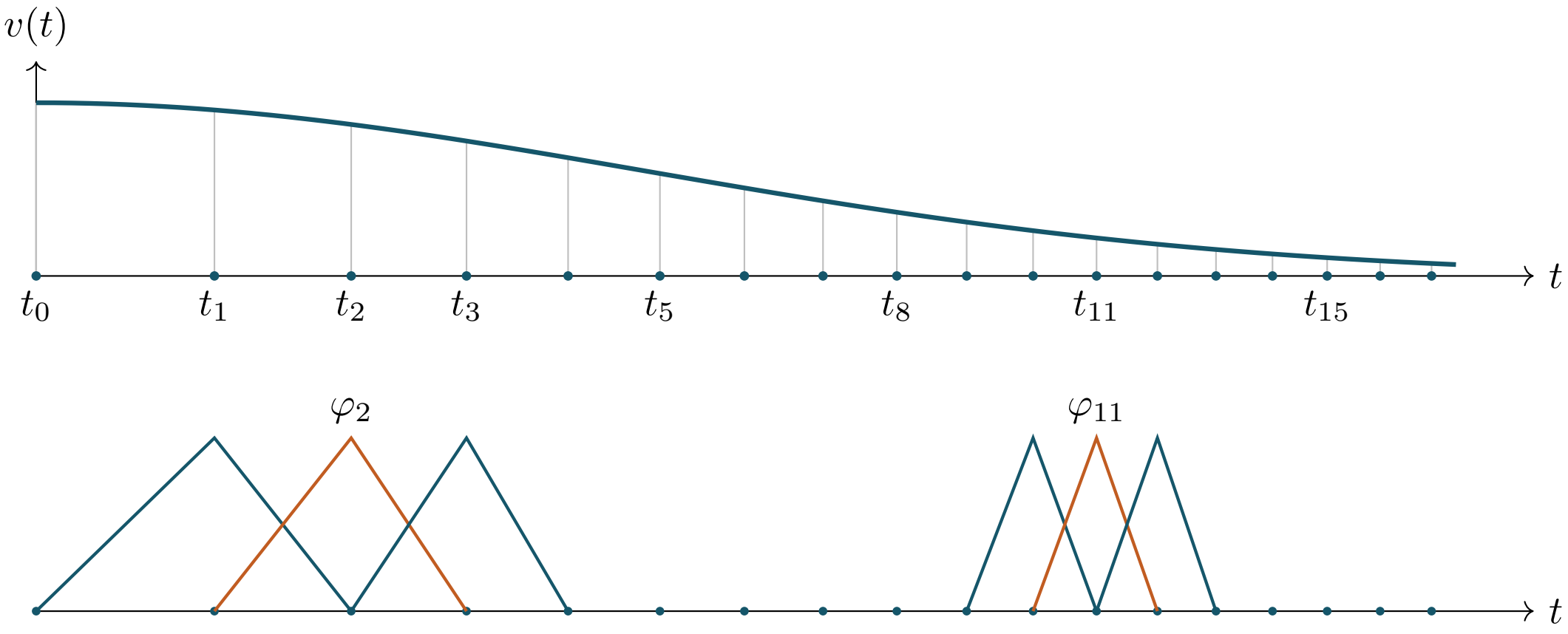
\begin{figure}[htbp]
\centering
\begin{tikzpicture}[x=3.85cm,y=1.55cm,font=\small]
\draw[->] (0,0) -- (3.48,0) node[right] {$t$};
\draw[->] (0,0) -- (0,1.24) node[above] {$v(t)$};
\foreach \j in {0,...,17}{
 \pgfmathsetmacro{\u}{sqrt(1+\j)-1}
 \draw[black!25] (\u,0) -- (\u,{exp(-\u*\u/4)});
 \fill[ink] (\u,0) circle (1.2pt);
}
\draw[ink,very thick,domain=0:3.3,samples=80] plot (\x,{exp(-\x*\x/4)});
\foreach \j in {0,1,2,3,5,8,11,15}{
 \node[below] at ({sqrt(1+\j)-1},0) {$t_{\j}$};
}
\begin{scope}[yshift=-3cm]
\draw[->] (0,0) -- (3.48,0) node[right] {$t$};
\foreach \j in {0,...,17}{
 \fill[ink] ({sqrt(1+\j)-1},0) circle (1.1pt);
}
\foreach \j/\colour in {1/ink,2/ochre,3/ink,10/ink,11/ochre,12/ink}{
 \draw[\colour,thick] ({sqrt(\j)-1},0) -- ({sqrt(\j+1)-1},1) -- ({sqrt(\j+2)-1},0);
}
\node[above] at ({sqrt(3)-1},1) {$\varphi_2$};
\node[above] at ({sqrt(12)-1},1) {$\varphi_{11}$};
\end{scope}
\end{tikzpicture}
\caption{The positive half-line for $\lambda=2$ and $\tau=\eta=0$. The upper panel shows the weight $\exp(-t^2/4)$ and the grid vertices. The lower panel shows two groups of neighbouring functions in the partition of unity. Each function has height one.}\label{fig:mesh}
\end{figure}

Figure~\ref{fig:mesh} shows how the support of $\varphi_j$ shrinks as $|j|$ grows. Only two such functions are nonzero between consecutive vertices. The decrease in one exactly offsets the increase in the other. In two dimensions, at an interior point of a product of two mesh intervals, four local approximations combine with nonnegative coefficients that sum to one. We can therefore construct local interpolants independently, even when their accuracy differs on neighbouring rectangles.

\subsection{Local interpolation and choice of levels}
Divide the entire interval $I_j$ into $2^\ell$ equal parts. Take $k=\max(1,r-1)$. We need degree $r-1$ to reproduce polynomials of degree $r-1$ and $k\ge1$ to include both endpoints as nodes on ordinary subintervals.
On each such subinterval, $U_\ell$ interpolates by a polynomial of degree at most $k$ at $k+1$ equally spaced nodes including the endpoints. The subdivision starts at the endpoints of $I_j$, so the interior vertex $t_j$ need not be a node. One exception to the endpoint rule matters. On a part adjacent to the excluded origin, the endpoint at zero lies outside $D$ and its value is unavailable. On this part we measure relative coordinates from zero and use the nodes
\[
 \frac1{k+1},\ \frac2{k+1},\ \ldots,\ 1 .
\]
The interpolants agree at shared endpoints. Set $U_{-1}=0$, $\Delta_\ell=U_\ell-U_{\ell-1}$. On $Q_J$ we use the Smolyak sum~\cite{Smolyak}
\[
 S_{J,M}f=\sum_{\ell\in\mathbb N_0^d,\ |\ell|_1\le M}
       (\Delta_{\ell_1}\otimes\cdots\otimes\Delta_{\ell_d})f .
\]
Each factor acts on the corresponding interval $I_{j_i}$. We decrease the level as $P_J$ increases, as suggested by Section~\ref{sec:idea}. For $N\ge2$ set
\begin{equation}\label{eq:alg}
 c=\frac{1+\theta}{2},\qquad M_J=\left\lceil c\log_2(N/P_J)\right\rceil,\qquad
 R_N f=\sum_{P_J\le N}\Phi_J S_{J,M_J}f .
\end{equation}
Extend each summand by zero outside $Q_J$. The extension is continuous across boundaries inside $\Omega$ because of the factor $\Phi_J$. The coefficients of the sampled values are bounded and have bounded support, so multiplication by $w$ puts them in $L_q$. The choice of $c$ meets two requirements. The cost is summable across layers for $c<1$, and the error on retained layers is summable for $cr>\alpha$ (see Section~\ref{sec:slope}). We will prove
\begin{equation}\label{eq:cost}
 \#\{\text{nodes of }R_N\}\lesssim N L(N)^{d-1},\qquad
 e(R_N)\lesssim N^{-\alpha}L(N)^{(d-1)\delta}.
\end{equation}

\subsection{Level allocation in the two-dimensional example}

Return to $d=2$, $r=1$, $p=4$, $q=2$ and $w(x)=\exp(-|x|^2/4)$. Here $\theta=1/2$, $\delta=1/4$, $\alpha=3/8$, $\beta=5/8$, $c=3/4$. Choose $N=16$. The parameter $N$ sets the cutoff for retaining rectangles. We count the samples only after choosing the local grids. For each integer $P_J\le16$ the required level is the smallest integer $M\ge0$ such that $2^{4M}P_J^3\ge16^3$.

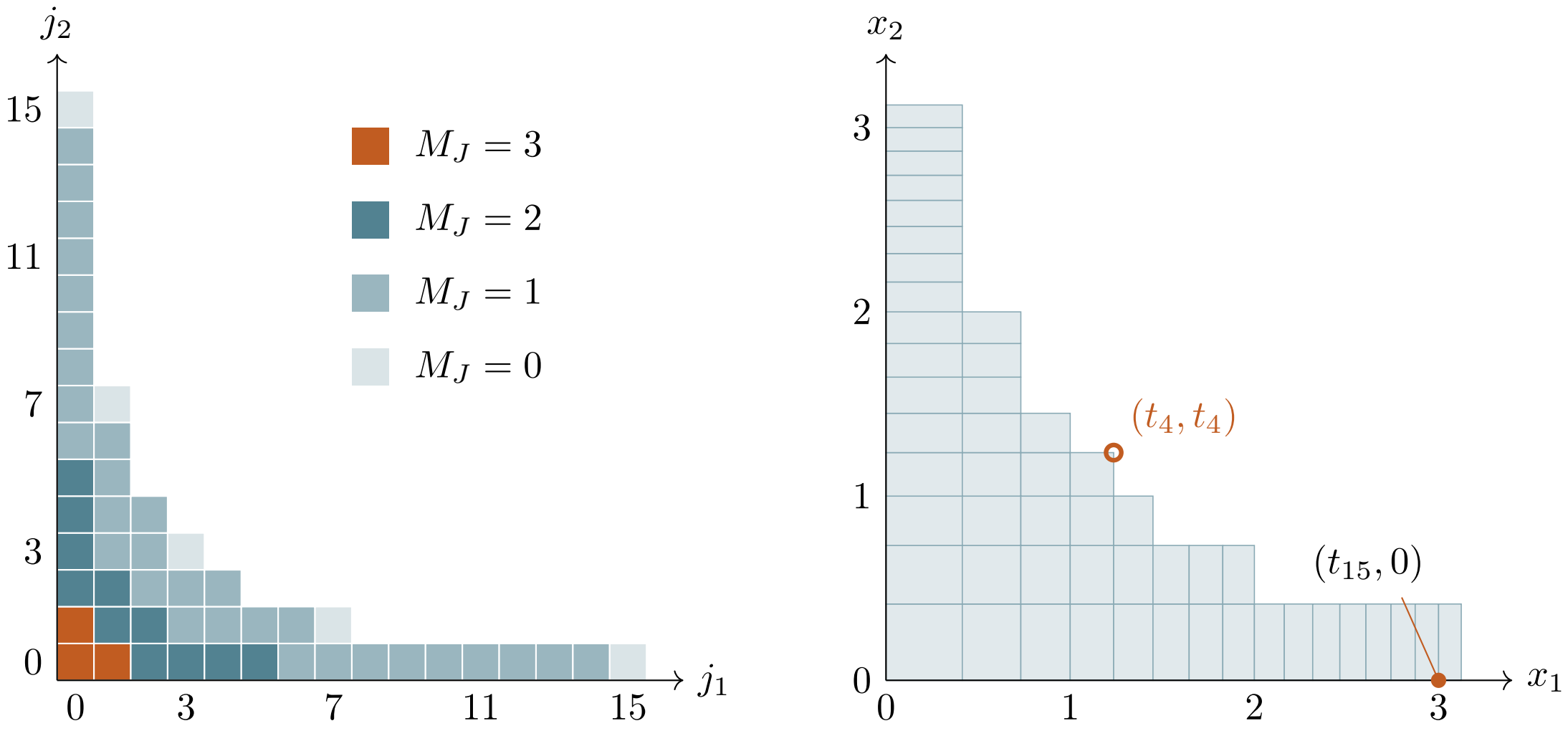
\begin{figure}[htbp]
\centering
\begin{tikzpicture}[font=\small]
\begin{scope}[x=.34cm,y=.34cm]
\foreach \u in {1,...,16}{
 \pgfmathtruncatemacro{\lastrow}{16/\u}
 \foreach \v in {1,...,\lastrow}{
  \pgfmathtruncatemacro{\prodval}{\u*\v}
  \def\shadebox{ink!16}
  \ifnum\prodval<16 \def\shadebox{ink!43}\fi
  \ifnum\prodval<7 \def\shadebox{ink!74}\fi
  \ifnum\prodval<3 \def\shadebox{ochre}\fi
  \filldraw[fill=\shadebox,draw=white,line width=.4pt]
    (\u-1,\v-1) rectangle (\u,\v);
 }}
\draw[->] (0,0)--(17,0) node[right] {$j_1$};
\draw[->] (0,0)--(0,17) node[above] {$j_2$};
\foreach \j in {0,3,7,11,15}{
 \node[below] at (\j+.5,0) {\j};
 \node[left] at (0,\j+.5) {\j};}
\foreach \y/\col/\lab in {14/ochre/3,12/ink!74/2,10/ink!43/1,8/ink!16/0}{
 \fill[\col] (8,\y) rectangle (9,\y+1);
 \node[right] at (9.3,\y+.5) {$M_J=\lab$};}
\end{scope}
\begin{scope}[xshift=7.65cm,x=1.7cm,y=1.7cm]
\foreach \u in {1,...,16}{
 \pgfmathtruncatemacro{\lastrow}{16/\u}
 \foreach \v in {1,...,\lastrow}{
 \filldraw[fill=ink!13,draw=ink!50,line width=.3pt]
 ({sqrt(\u)-1},{sqrt(\v)-1}) rectangle ({sqrt(\u+1)-1},{sqrt(\v+1)-1});
 }}
\draw[->] (0,0)--(3.4,0) node[right] {$x_1$};
\draw[->] (0,0)--(0,3.4) node[above] {$x_2$};
\foreach \j in {0,1,2,3}{
 \node[below] at (\j,0) {\j};
 \node[left] at (0,\j) {\j};}
\draw[ochre,very thick] ({sqrt(5)-1},{sqrt(5)-1}) circle (2pt)
 node[above right] {$(t_4,t_4)$};
\fill[ochre] (3,0) circle (2pt);
\node[above left] at (3,.45) {$(t_{15},0)$};
\draw[ochre] (3,0)--(2.8,.45);
\end{scope}
\end{tikzpicture}
\caption{Selection for $N=16$ in the first quadrant. Each cell on the left represents a pair of nonnegative indices. The right panel shows the corresponding products $[t_{j_1},t_{j_1+1}]\times[t_{j_2},t_{j_2+1}]$. The overlapping supports of $\Phi_J$ are wider than these cells.}\label{fig:select}
\end{figure}

For example, on the central rectangle $P_J=1$ and $M_J=3$. For $J=(1,1)$ we obtain $P_J=4$ and $M_J=2$. Compare the two vertices marked in Figure~\ref{fig:select}. For $(15,0)$ we have $P_J=16$ and $M_J=0$. For $(4,4)$ we have $P_J=25$, so the corresponding local operator is absent. Yet the first vertex lies at distance $3$ from the origin and the second at only $\sqrt2(\sqrt5-1)$. For mixed smoothness, Euclidean distance alone does not determine the order of selection.

\subsection{Which values do we need?}

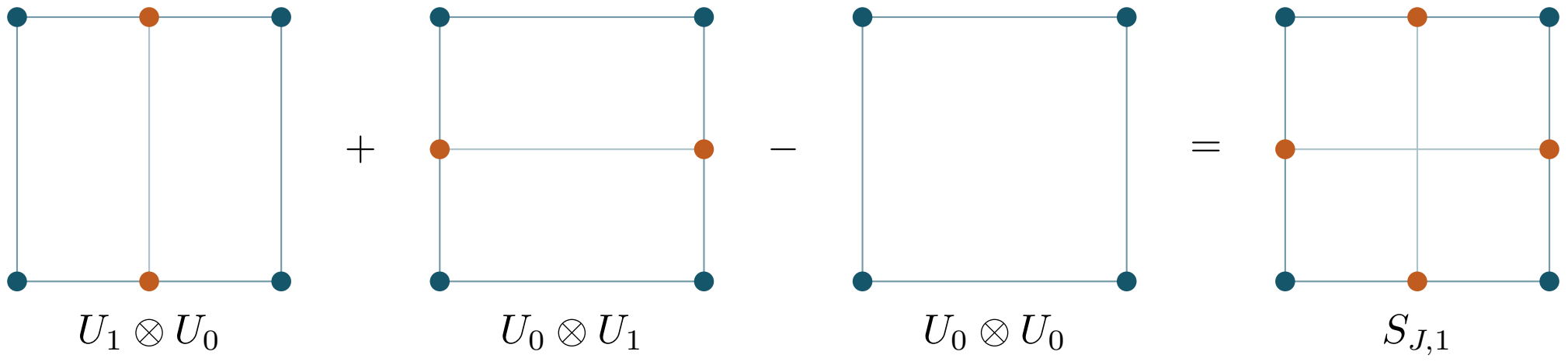
\begin{figure}[htbp]
\centering
\begin{tikzpicture}[x=1cm,y=1cm,font=\small]
\foreach \pos/\nx/\ny/\lab in {0/2/1/{U_1\otimes U_0},3.6/1/2/{U_0\otimes U_1},7.2/1/1/{U_0\otimes U_0},10.8/2/2/{S_{J,1}}}{
 \begin{scope}[xshift=\pos cm]
 \draw[ink!60] (0,0) rectangle (2.25,2.25);
 \ifnum\nx=2 \draw[ink!35] (1.125,0)--(1.125,2.25);\fi
 \ifnum\ny=2 \draw[ink!35] (0,1.125)--(2.25,1.125);\fi
 \foreach \a in {0,...,\nx}{
  \foreach \b in {0,...,\ny}{
   \pgfmathtruncatemacro{\midpt}{(\a==1)*(\nx==2)+(\b==1)*(\ny==2)}
   \ifnum\midpt=0 \fill[ink] ({2.25*\a/\nx},{2.25*\b/\ny}) circle (2.4pt);\fi
   \ifnum\midpt=1 \fill[ochre] ({2.25*\a/\nx},{2.25*\b/\ny}) circle (2.4pt);\fi
  }}
 \node[below] at (1.125,-.15) {$\lab$};
 \end{scope}}
\node at (2.925,1.125) {$+$};
\node at (6.525,1.125) {$-$};
\node at (10.125,1.125) {$=$};
\end{tikzpicture}
\caption{Nodes of the three interpolants and their union. The signs refer to the operators. In the last grid the two interior lines cross at a point outside the node set.}\label{fig:stencil}
\end{figure}

Let $J=(3,1)$. Then $P_J=8$ and $M_J=1$. Rescaling each axis reduces the problem to the unit square. The sum includes the level pairs $(0,0)$, $(1,0)$ and $(0,1)$. Expanding the differences gives
\[
 S_{J,1}=U_1\otimes U_0+U_0\otimes U_1-U_0\otimes U_0.
\]
Each of the first two terms uses the four corners and the midpoints of two opposite sides. The last term uses only the corners and removes the duplicate contribution of the coarse interpolant. Figure~\ref{fig:stencil} shows all eight nodes. This local formula does not sample the centre.

\subsection{From local sample counts to the total number of nodes}

In our example the univariate grids are nested. Level zero contains both endpoints, and level $a\ge1$ adds $2^{a-1}$ midpoints. Denote these counts by $b_0=2$ and $b_a=2^{a-1}$. Assign each node to the pair of levels at which its coordinates first appear. The number of distinct nodes in one rectangle is then $\sum_{a+b\le M}b_a b_b$. A full grid with the same finest spacing along each axis contains $(2^M+1)^2$ nodes.

\begin{center}
\begin{tabular}{ccrrrr}
\toprule
$M_J$ & $P_J$ & Number of indices $J$ & Sparse grid & Full grid & Samples per layer\\
\midrule
3 & $1,2$ & 5 & 37 & 81 & 185\\
2 & $3,\ldots,6$ & 28 & 17 & 25 & 476\\
1 & $7,\ldots,15$ & 88 & 8 & 9 & 704\\
0 & $16$ & 16 & 4 & 4 & 64\\
\midrule
& Total & 137 & & & 1429\\
\bottomrule
\end{tabular}
\end{center}

The count includes all choices of signs for the indices. The last column counts nodes separately for each rectangle, so a node shared by neighbouring rectangles appears several times. Direct enumeration by computer gives 813 distinct points in the union of the local grids. The budget estimate in Section~\ref{sec:sum} does not rely on shared nodes.

\section{Localization of the norm}\label{sec:local}

\subsection{Point values}
The weight is bounded away from zero on every closed rectangle contained in $\Omega$. For a smooth function on an interval $I$, averaging the fundamental theorem of calculus over the initial point gives
\[
 |g(x)|\le |I|^{-1/p}\|g\|_{p,I}+|I|^{1-1/p}\|g'\|_{p,I}.
\]
Here $\|\cdot\|_{p,I}$ denotes the norm in $L_p(I)$. Applying this estimate successively in each coordinate bounds the supremum on a rectangle by a sum of norms of mixed derivatives with $m_i\in\{0,1\}$.

\begin{lemma}\label{lem:cont}
Every $f\in V$ agrees almost everywhere on $\Omega$ with a unique continuous function on $\Omega$.
\end{lemma}

\begin{proof}
Mollify $f$ by convolution inside a slightly larger rectangle. The derivatives of the mollifications converge in $L_p$ on the smaller rectangle. Applying the estimate to differences gives uniform convergence there. On overlaps the continuous representatives agree almost everywhere and hence everywhere. This gives the desired representative on $\Omega$. Continuity implies uniqueness.
\end{proof}

\subsection{Compensating for the shrinking mesh}

Derivatives of different orders scale differently when we map a rectangle to the unit cube. To compare with the derivative of order $r$ in each coordinate, we must multiply $\partial^m f$ by $\prod_i h_i^{m_i-r}$. For $m_i<r$ these factors can grow without bound. We explain how the original norm controls the resulting products.
Set $H(t)=(1+|t|)^{\lambda-1}$. We will see that on each mesh interval $H$ is comparable to the reciprocal of its length. We can thus replace factors $h_i^{-1}$ by multiplication by $H$. This calls for a weighted Hardy-type inequality. We claim that
\begin{equation}\label{eq:hardy}
 \|vHg\|_p\lesssim\|vg\|_p+\|vg'\|_p .
\end{equation}
It suffices to consider locally absolutely continuous functions on $D$ for which the right-hand side is finite. For $t>0$ the function $B=v^p H^{p-1}$ satisfies
\[
 \frac{B'(t)}{B(t)}=\frac{p\tau}{t}+
 \frac{p\eta+(\lambda-1)(p-1)}{1+t}-pA\lambda t^{\lambda-1}.
\]
Consequently, $-B'\ge c_0v^p H^p$ on $[R,\infty)$ for some $c_0>0$ and $R>1$. Choose a smooth nondecreasing function $\chi$ equal to zero up to $R$ and one beyond $R+1$. On the finite interval $[R,T]$, $T>R+1$, integration by parts gives
\[
 c_0\int_R^T\chi v^p H^p|g|^p
 \le -B(T)|g(T)|^p+\int_R^T \chi' B |g|^p
         +p\int_R^T\chi B |g|^{p-1}|g'|.
\]
The first term is nonpositive and the second is bounded by a constant times $\|vg\|_p^p$. Young's inequality bounds the last term by half the left-hand side plus $C\|vg'\|_p^p$. Absorbing this half into the left-hand side, we may let $T$ tend to infinity. Reflection gives the same estimate on the negative half-line, and $H$ is bounded on the remaining central interval. This proves~\eqref{eq:hardy} without integrating across zero.

When the derivative falls on $H^{a-1}$, the resulting term is controlled by the same power of $H$. Indeed, $|H'|\lesssim H$ almost everywhere. Applying~\eqref{eq:hardy} to $H^{a-1}g$ and using induction for $g$ and $g'$ gives, for integers $a\ge1$,
\[
 \|vH^a g\|_p\lesssim\sum_{i=0}^a\|vg^{(i)}\|_p .
\]
Apply this inequality successively in each coordinate. For every $m$ in~\eqref{eq:norm}, Fubini's theorem gives
\begin{equation}\label{eq:mixed}
 \left\|w\prod_i H(x_i)^{r-m_i}\partial^m f\right\|_p\lesssim\|f\|_V .
\end{equation}
Indeed, on almost every line parallel to a coordinate axis, weak derivatives agree with the derivatives of the corresponding sections. To see this, mollify locally on a countable exhaustion by interior rectangles and select a subsequence converging in the one-dimensional Sobolev norms on almost every section. Factors involving the other coordinates are constant on each such line. The order of differentiation in each variable is at most $r$.

Let $h_i=|I_{j_i}|$, the full length of the support interval, comparable to the adjacent mesh size in Section~\ref{sec:idea}. By the mean value theorem, on $Q_J$ we have
\[
 h_i\asymp(1+|j_i|)^{-\theta},\qquad H(x_i)\asymp h_i^{-1}.
\]
For $K\subset Q_J$ write
\[
 E_{J,K}^p=\sum_{0\le m\le r}
 \left(\prod_i h_i^{p(m_i-r)}\right)\|w\partial^m f\|_{p,K}^p,
 \qquad E_J=E_{J,Q_J}.
\]
By~\eqref{eq:mixed} and the bounded overlap of the covering,
\begin{equation}\label{eq:energy}
 \sum_J E_J^p\lesssim\|f\|_V^p .
\end{equation}
This sum will allow us to control the error on all rectangles at once.

\section{Interpolation on a single rectangle}\label{sec:interp}

\subsection{Why we can avoid sampling at zero}
On $I_j$ the oscillation of $|t|^\lambda$ is bounded uniformly in $j$ because the interval length is comparable to $H(t)^{-1}$. On intervals that do not abut an excluded origin, $v$ is comparable to a constant depending on $j$, with a uniform bound on the ratio of its supremum to its infimum. For the power factor this follows from the bounded ratio of the absolute values of the endpoints away from zero. When $\tau=0$ we may include intervals crossing zero. When zero is excluded, $v(t)\asymp |t|^\tau$ on an interval adjacent to it. By reflection it suffices to consider the positive half-line.

Let $h=|I_j|$, $\ell\ge1$. Take a subinterval $K$ of the previous level containing $x$. Its length is $|K|=h2^{1-\ell}$. We will show that
\begin{equation}\label{eq:detail}
 v(x)|\Delta_\ell g(x)|\lesssim |K|^{r-1/p}\|vg^{(r)}\|_{p,K}.
\end{equation}
The two interpolation errors involve $K$ and the half of $K$ containing $x$ (either half at their common endpoint).
If $K$ does not abut an excluded origin, $v$ is comparable to a constant on $K$. Indeed, even when $I_j$ abuts the excluded origin, each subdivision interval away from zero has endpoints in the ratio $(a+1)/a\le2$ for an integer $a\ge1$, after reflection if necessary.
Then~\eqref{eq:detail} follows from the usual Taylor remainder estimate for Lagrange interpolation on the two intervals of lengths $u=|K|$ and $u=|K|/2$.

If $K$ abuts an excluded origin, subtract on each subinterval the Taylor polynomial of degree $r-1$ about the endpoint farther from zero. Interpolation reproduces this polynomial. On the subinterval $(0,u]$ adjacent to zero the remainder at $y\in(0,u]$ is
\[
 g(y)-\sum_{i=0}^{r-1}\frac{g^{(i)}(u)}{i!}(y-u)^i
 =\frac1{(r-1)!}\int_u^y g^{(r)}(t)(y-t)^{r-1}\,dt ,
\]
where $y$ is either $x$ or a node, and $t$ is the integration variable. Since $0<y\le t\le u$ and $v(t)\asymp t^\tau$, we have $v(y)\lesssim v(t)$. For nodes $\xi\ge u/(k+1)$ we have $x\le u\le(k+1)\xi$, hence $v(x)\lesssim v(\xi)$. On the other subinterval the ratio of the endpoints is at most two, which also gives the bound at the nodes. By H\"older's inequality and boundedness of the Lagrange basis, the remainder and its interpolant, each multiplied by $v$, are bounded by $Cu^{r-1/p}\|vg^{(r)}\|_{p,K}$. Subtracting the two interpolation errors proves~\eqref{eq:detail}.
For $\ell=0$ we use instead
\begin{equation}\label{eq:base}
 v(x)|U_0g(x)|\lesssim\sum_{a=0}^1 h^{a-1/p}\|vg^{(a)}\|_{p,I_j}.
\end{equation}
For each node we can choose an adjacent interval of length comparable to $h$ on which the weight is comparable to its value at the node. Moreover, $v(x)\lesssim v(\xi)$ for $x\in I_j$. Indeed, away from zero the weight is comparable to a constant on $I_j$, while on the interval abutting the excluded origin the argument above with $u=h$ gives $x\le h\le(k+1)\xi$. The pointwise estimate in Section~\ref{sec:local} and boundedness of the Lagrange basis now give the result.

\subsection{Mixed differences}

First consider the level pair $(\ell_1,0)$ with $\ell_1>0$. In the first coordinate the difference annihilates polynomials of degree at most $r-1$. In the second coordinate the base interpolant preserves constants. Thus we need both $\partial^{(r,0)}f$ and $\partial^{(r,1)}f$ on the right-hand side. Factoring out $h_2^{r-1/p}$ leaves the respective factors $h_2^{-r}$ and $h_2^{1-r}$. These are precisely the two factors in $E_{J,K}$. When both levels are positive, $\partial^{(r,r)}f$ suffices.

Let $T_\ell$ denote the tensor product of differences in the definition of $S_{J,M}$. Partition $Q_J$ into products $K$ of subintervals of the preceding level, retaining the entire interval when $\ell_i=0$. For $x\in K$ we have
\begin{equation}\label{eq:tensor}
 |w(x)T_\ell f(x)|\lesssim
 \prod_i(h_i2^{-\ell_i})^{r-1/p} E_{J,K}.
\end{equation}
We illustrate the order in which to apply the univariate estimates for a smooth function. Return to the pair $(\ell_1,0)$ and write $K=K_1\times I_{j_2}$. A parenthesized superscript on an operator identifies the variable on which it acts. Fix $x_2$ and set
\[
 g(s)=(U_0^{(2)}f)(s,x_2),\qquad
 g^{(r)}(s)=(U_0^{(2)}\partial_1^r f)(s,x_2).
\]
The second equality holds because the nodes and coefficients for interpolation in the second variable are independent of $s$. Applying~\eqref{eq:detail} to $g$ and multiplying by $v(x_2)$ gives
\[
 |w(x)T_{(\ell_1,0)}f(x)|
 \lesssim |K_1|^{r-1/p}
 \big\|v(s)v(x_2)(U_0^{(2)}\partial_1^r f)(s,x_2)\big\|_{L_p(K_1,ds)} .
\]
Inside this norm, for each $s$ apply~\eqref{eq:base} to $t\mapsto\partial_1^r f(s,t)$. By the triangle inequality and Fubini's theorem, the norm on the right is bounded by a constant times
\[
 \sum_{a=0}^1 h_2^{a-1/p}\|w\partial^{(r,a)}f\|_{p,K}
 \lesssim h_2^{r-1/p}E_{J,K}.
\]
Since $|K_1|=2h_1 2^{-\ell_1}$, this proves~\eqref{eq:tensor} for the chosen pair. In general, proceed coordinate by coordinate. A positive level requires the derivative of order $r$. At level zero we sum over $a=0,1$ with factors $h_i^{a-r}$ after extracting $h_i^{r-1/p}$. The remaining sum has at most $2^d$ terms and is bounded by a constant times $E_{J,K}$ by H\"older's inequality.

So far we have assumed smoothness. If the closure of $K$ lies in $\Omega$ (as it always does for $\tau=0$), the estimates extend to arbitrary $f\in V$ by local mollification as in the proof of Lemma~\ref{lem:cont}. It remains to handle $\tau>0$ near the excluded coordinate hyperplanes.
Fix $x$ and $\ell$. After reflection in the relevant coordinates, each node on a part adjacent to zero satisfies $\xi\ge u/(k+1)>0$.
The finitely many Taylor integration intervals therefore stay away from zero, and we choose the averaging intervals in~\eqref{eq:base} to do so as well.
Trim a thin strip along each excluded face of $K$, leaving a closed rectangle $K'\subset\Omega$ that contains $x$, the nodes used at $x$ and every product of these integration and averaging intervals.

The trimming affects only the domain of integration. The nodes and mesh lengths remain unchanged. In the pointwise argument above we may thus bound the integrals by norms on $K'$ before enlarging them to norms on $K$.
Multiply $f$ by a smooth function compactly supported
in $\Omega$ and equal to one in a neighbourhood of $K'$, then mollify the product. Near $K'$ the derivatives of the mollifications $f_\varepsilon$ are the mollifications of the weak derivatives of $f$, and the estimates apply to $f_\varepsilon$ on $K'$. The left-hand side depends on only finitely many values, which converge to those of the continuous representative.
For fixed $K'$ the weight is bounded above and away from zero there. Local $L_p$ convergence of the derivatives therefore gives $E_{J,K'}(f_\varepsilon)\to E_{J,K'}(f)$, where we indicate the function explicitly. Finally $E_{J,K'}(f)\le E_{J,K}(f)$. The constant in~\eqref{eq:tensor} is independent of the amount trimmed.

The number of pieces $K$ is at most $2^{|\ell|_1}$, each of volume at most $C2^{-|\ell|_1}\prod_i h_i$. Taking the norm in~\eqref{eq:tensor} over $K$ contributes a factor $|K|^{1/q}$. Thus each length $h_i2^{-\ell_i}$ occurs with exponent $r-1/p+1/q=r+\delta$. The pieces $K$ intersect only along their boundaries, so
\[
 \sum_K E_{J,K}^{p}=E_J^p,\qquad
 \left(\sum_K E_{J,K}^q\right)^{1/q}
 \le 2^{|\ell|_1\delta}\left(\sum_K E_{J,K}^p\right)^{1/p}.
\]
Combining these factors gives
\[
 \|wT_\ell f\|_{q,Q_J}
 \lesssim \left(\prod_i h_i^{r+\delta}\right)
     2^{-|\ell|_1(r+\delta)} 2^{|\ell|_1\delta} E_J
 \lesssim P_J^{-\beta}2^{-r|\ell|_1} E_J .
\]
For each $s\ge0$ there are $\binom{s+d-1}{d-1}$ multi-indices $\ell$ with $|\ell|_1=s$. The series converges absolutely in the weighted $L_q$ norm. Its rectangular partial sums telescope to tensor product interpolants. Fix a point of $\Omega$ in the rectangle. The pieces containing it shrink to that point and eventually lie in a compact neighbourhood inside $\Omega$. On these pieces the interpolation operators have uniformly bounded supremum norms, so continuity gives convergence to $f$ at the point. This identifies the sum with $f$ almost everywhere. Summing the tail (see~\cite[Section~2.3]{DTU} for the order of such a sum) and, separately, the full series yields
\begin{align}
 \|w(f-S_{J,M}f)\|_{q,Q_J}
 &\lesssim P_J^{-\beta}2^{-rM}(1+M)^{d-1}E_J,\label{eq:local}\\
 \|wf\|_{q,Q_J}&\lesssim P_J^{-\beta}E_J .\label{eq:omit}
\end{align}

\section{Sampling budget and global error}\label{sec:sum}

\subsection{Counting rectangles}\label{sec:countsub}
For $Y\ge1$ we have
\begin{equation}\label{eq:count}
 \#\{J:P_J\le Y\}\asymp Y L(Y)^{d-1}.
\end{equation}
This is the standard cardinality estimate for a hyperbolic cross. The map $J\mapsto(1+|j_1|,\ldots,1+|j_d|)$ sends labels to $\mathbb N^d$ and turns $P_J$ into the product of the coordinates. Each point has between one and $2^d$ preimages, even with two boundary vertices. The number of points in $\mathbb N^d$ whose coordinate product is at most $Y$ differs by at most a factor $3^d$ from the cardinality of the hyperbolic cross
$\Gamma(K)=\{s\in\mathbb Z^d:\prod_i\max(|s_i|,1)\le K\}$
with $K=\lfloor Y\rfloor$, which has order $YL(Y)^{d-1}$ by~\cite[Section~2.3]{DTU}. For $1\le Y<2$ both sides of~\eqref{eq:count} lie between positive constants. For large $Y$ the lower bound still holds if we restrict the labels to $j_i\ge1$. Indeed, then $1+j_i\le2j_i$, so all labels with $j_i\ge1$ and $\prod_{i}j_i\le2^{-d}Y$ satisfy $P_J\le Y$. By the same estimate their number is bounded below by a constant times $2^{-d}YL(2^{-d}Y)^{d-1}\asymp YL(Y)^{d-1}$.

\subsection{Sampling cost}\label{sec:costsub}
Each difference $T_\ell$ requires at most $C2^{|\ell|_1}$ values. Thus $Q_J$ needs at most $C2^{M_J}(1+M_J)^{d-1}$ values, by the usual count for a step hyperbolic cross~\cite[Section~2.3]{DTU}. See also Lemma~3.6 in~\cite{BG}. Group the retained rectangles into layers $2^\kappa\le N/P_J<2^{\kappa+1}$, $\kappa\ge0$. On each such layer $c\kappa\le M_J<c(\kappa+1)+1$ and, by~\eqref{eq:count}, the number of labels is at most $CN2^{-\kappa}L(N)^{d-1}$. The total cost is bounded by
\[
 CN L(N)^{d-1}\sum_{\kappa\ge0}2^{-\kappa(1-c)}(1+\kappa)^{d-1}.
\]
The series converges for $c<1$. Repeated nodes can be merged.

\subsection{Error}
Let $b_J=P_J^{-\beta}2^{-rM_J}(1+M_J)^{d-1}$ for $P_J\le N$ and $b_J=P_J^{-\beta}$ otherwise. Let $\widetilde S_J$ denote $S_{J,M_J}$ on retained rectangles and the zero operator on discarded ones. Then $f-R_N f=\sum_J\Phi_J(f-\widetilde S_J f)$, with the number of nonzero terms at each point bounded in terms of $d$ alone. The partition of unity, the bounded overlap of the covering and estimates~\eqref{eq:energy}, \eqref{eq:local} and~\eqref{eq:omit} give
\[
 \|w(f-R_N f)\|_q\lesssim\|(b_J E_J)_J\|_{\ell_q}
 \le\|(b_J)_J\|_{\ell_t}\|(E_J)_J\|_{\ell_p}
 \lesssim\|(b_J)_J\|_{\ell_t}\|f\|_V,
 \qquad 1/t=\delta .
\]
For $\delta=0$ we take $t=\infty$ here and below.

On retained layer $\kappa$ each $b_J$ is at most $C N^{-\beta}2^{\kappa(\beta-cr)}(1+\kappa)^{d-1}$. Multiplying by the number of labels raised to the power $\delta$ changes the exponent of $2^\kappa$ to $\beta-cr-\delta=\alpha-cr$. The norm on this layer is therefore at most
\[
 C N^{-\alpha}L(N)^{(d-1)\delta}
 2^{-\kappa(cr-\alpha)}(1+\kappa)^{d-1}.
\]
For the discarded layer $2^\kappa<P_J/N\le2^{\kappa+1}$, the same argument using~\eqref{eq:count} gives the bound
\[
 C N^{-\alpha}2^{-\kappa\alpha}(L(N)+\kappa)^{(d-1)\delta}.
\]
Both bounds are summable over $\kappa$ because
\[
 cr-\alpha=(1-\theta)(r/2+\delta)>0,\qquad \alpha>0 .
\]
This proves~\eqref{eq:cost}. In particular, we use $\alpha>0$ to control the discarded rectangles.

\subsection{Choosing the refinement rate}\label{sec:slope}

\begin{figure}[htbp]
\centering
\begin{tikzpicture}
\begin{axis}[width=10cm,height=5.6cm,ymode=log,
 xmin=0,xmax=40,ymin=0.003,ymax=60,
 xlabel={$\kappa$},ylabel={layer factor},
 legend pos=north west,legend cell align=left,
 legend style={font=\footnotesize,draw=none,fill=none},
 tick label style={font=\footnotesize},label style={font=\small}]
\addplot[ink,very thick,domain=0:40,samples=161] {2^(-3*x/8)*(1+x)};
\addlegendentry{error: $2^{-3\kappa/8}(1+\kappa)$}
\addplot[ochre,very thick,domain=0:40,samples=161] {2^(-x/4)*(1+x)};
\addlegendentry{cost: $2^{-\kappa/4}(1+\kappa)$}
\addplot[gray,thick,dashed,domain=0:40,samples=2] {1+x};
\addlegendentry{$c=\alpha/r$ (error) or $c=1$ (cost): $1+\kappa$}
\end{axis}
\begin{scope}[yshift=-1.75cm,x=8cm,font=\small]
\draw[->] (0.35,0)--(1.08,0);
\foreach \t/\lab in {0.375/{$\alpha/r=\tfrac38$},0.5/{$\theta=\tfrac12$},0.75/{$c=\tfrac34$},1/{$1$}}{
 \draw (\t,0.1)--(\t,-0.1);
 \node[below] at (\t,-0.1) {\lab};}
\draw[ink,line width=2.5pt,opacity=.35] (0.375,0)--(1,0);
\fill[ochre] (0.75,0) circle (2.2pt);
\end{scope}
\end{tikzpicture}
\caption{Factors for layer $\kappa$ in the error bound, $2^{-\kappa(cr-\alpha)}(1+\kappa)^{d-1}$, and the cost bound, $2^{-\kappa(1-c)}(1+\kappa)^{d-1}$, for the introductory example with $d=2$, $r=1$, $p=4$, $q=2$, $\lambda=2$, so that $\theta=1/2$, $\delta=1/4$, $\alpha=3/8$ and $c=3/4$. The dashed line shows the common factor at the endpoints, $c=\alpha/r$ for the error and $c=1$ for the cost. The lower panel shows the interval $(\alpha/r,1)$ of admissible values of $c$.}\label{fig:layers}
\end{figure}
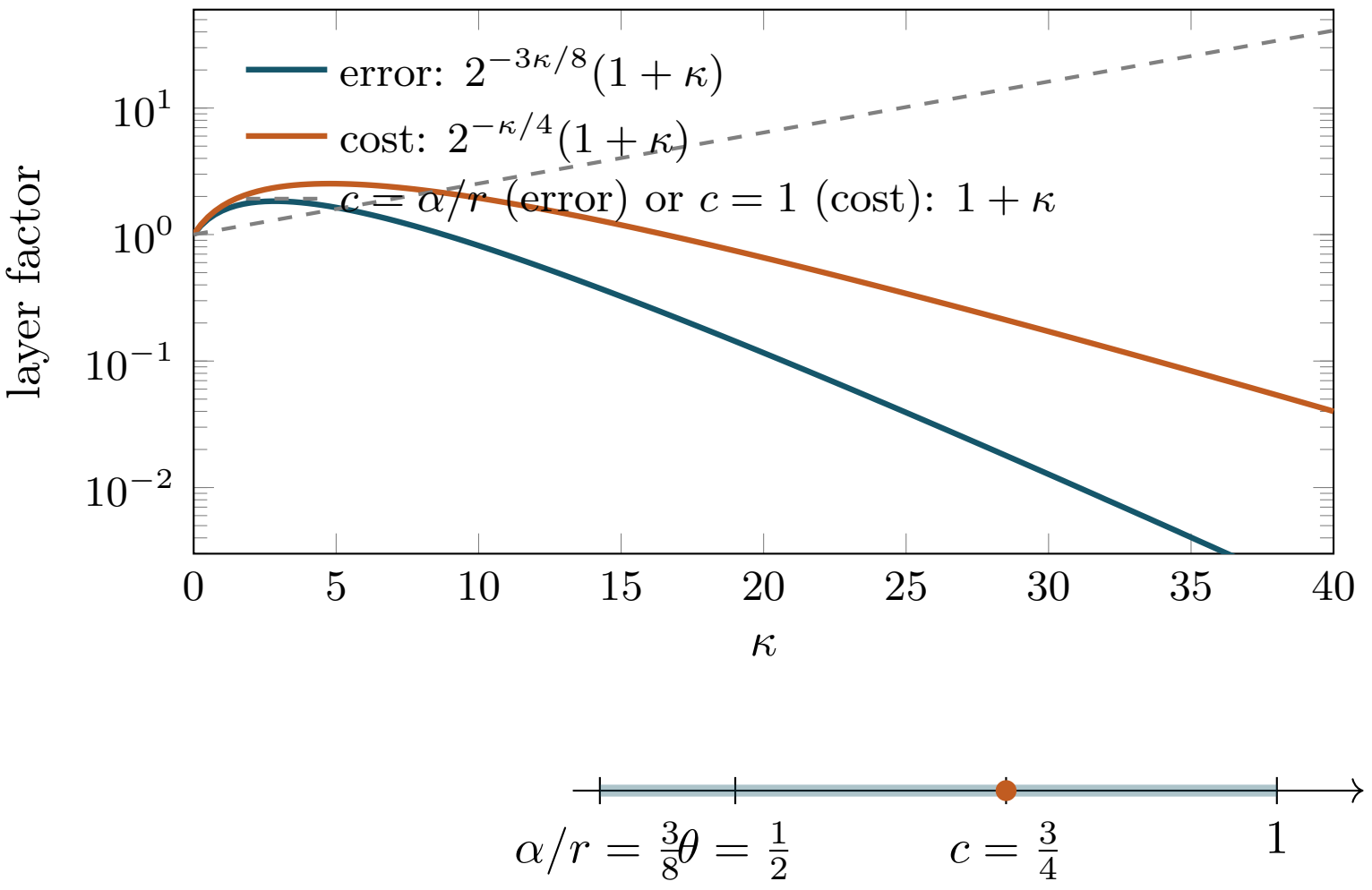

We can now explain the choice of $c$ in~\eqref{eq:alg}. Moving one layer closer to the centre halves the rectangle count in the budget estimate, while the node count per rectangle grows by roughly a factor $2^c$ if we temporarily ignore polynomial factors in $\kappa$. Hence the requirement $c<1$. In the error estimate, refinement contributes a factor $2^{-cr}$ that must offset the growth factor $2^\alpha$. Thus both series converge provided that
\[
 \frac{\alpha}{r}<c<1,\qquad
 \frac{\alpha}{r}=\theta-\frac{\delta}{\lambda r}\le\theta.
\]
The midpoint of $(\theta,1)$ works for all admissible $p,q,r$ at a given $\lambda$. The factor $(1+M)^{d-1}$ in~\eqref{eq:local}, typical of sparse grids, enters the estimate for layer $\kappa$ as $(1+\kappa)^{d-1}$. The factor $2^{-\kappa(cr-\alpha)}$ dominates this polynomial, so it affects only the constant. The logarithmic power in~\eqref{eq:result} comes entirely from the rectangle count~\eqref{eq:count}. Figure~\ref{fig:layers} shows these factors for the introductory example with $d=2$.

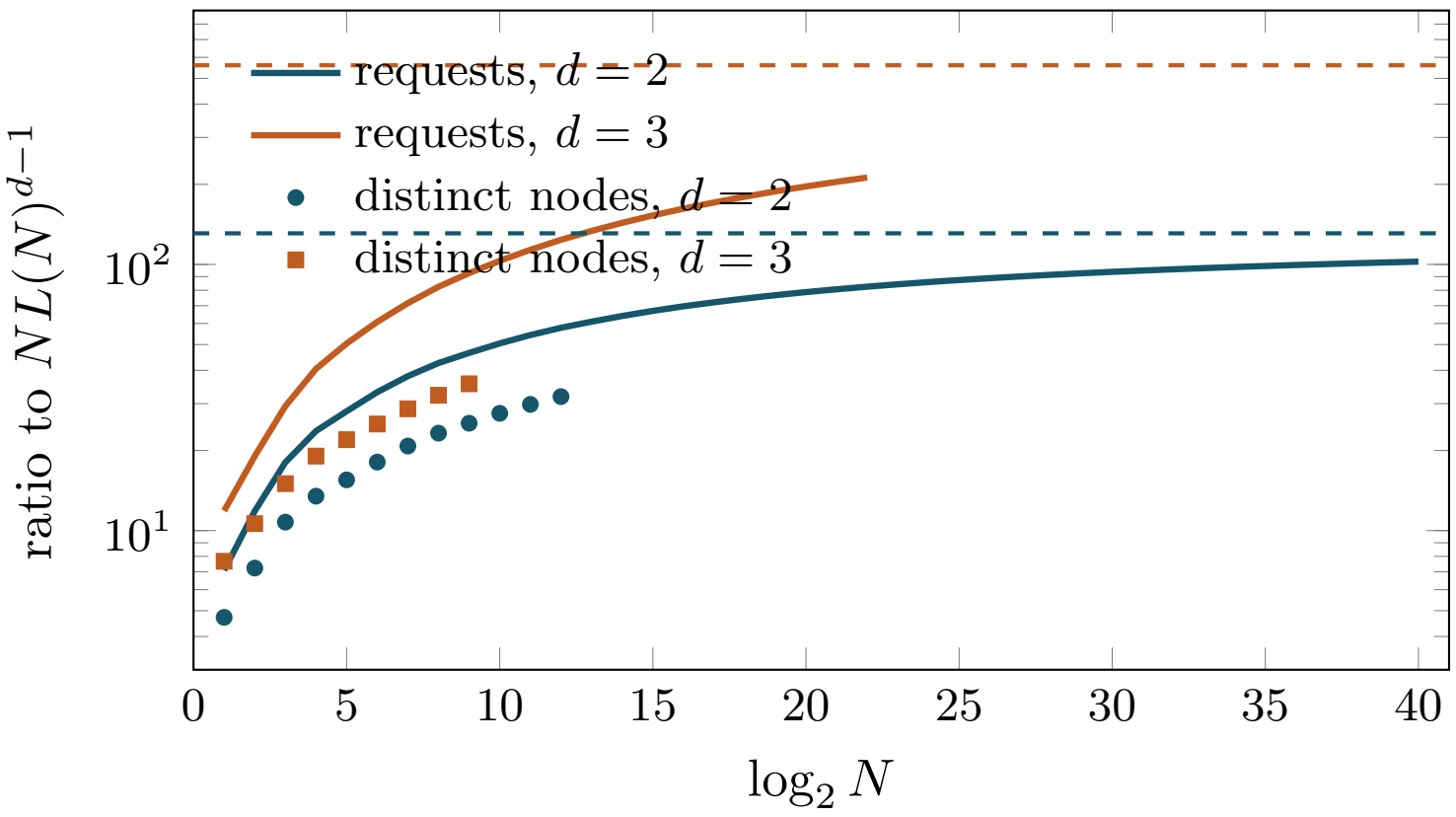
\begin{figure}[htbp]
\centering
\begin{tikzpicture}
\begin{axis}[width=10cm,height=6cm,ymode=log,
 xmin=0,xmax=41,ymin=3,ymax=900,
 xlabel={$\log_2 N$},ylabel={ratio to $NL(N)^{d-1}$},
 legend pos=north west,legend cell align=left,
 legend style={font=\footnotesize,draw=none,fill=none},
 tick label style={font=\footnotesize},label style={font=\small}]
\addplot[ink,very thick] coordinates {(1,7.09)(2,11.84)(3,18.06)(4,23.67)(5,28.08)(6,33.13)(7,38.05)(8,42.61)(9,46.51)(10,50.50)(11,54.29)(12,57.82)(13,60.96)(14,64.03)(15,66.92)(16,69.62)(17,72.08)(18,74.44)(19,76.66)(20,78.75)(21,80.67)(22,82.50)(23,84.23)(24,85.86)(25,87.37)(26,88.81)(27,90.16)(28,91.45)(29,92.65)(30,93.80)(31,94.88)(32,95.91)(33,96.88)(34,97.80)(35,98.68)(36,99.52)(37,100.31)(38,101.07)(39,101.79)(40,102.48)};
\addlegendentry{requests, $d=2$}
\addplot[ochre,very thick] coordinates {(1,11.86)(2,19.05)(3,29.36)(4,40.53)(5,50.46)(6,60.86)(7,71.58)(8,82.40)(9,92.80)(10,103.19)(11,113.53)(12,123.77)(13,133.67)(14,143.35)(15,152.81)(16,162.06)(17,171.01)(18,179.72)(19,188.18)(20,196.41)(21,204.38)(22,212.10)};
\addlegendentry{requests, $d=3$}
\addplot[ink,only marks,mark=*,mark size=1.4pt] coordinates {(1,4.72)(2,7.23)(3,10.76)(4,13.47)(5,15.51)(6,18.09)(7,20.78)(8,23.23)(9,25.32)(10,27.58)(11,29.80)(12,31.87)};
\addlegendentry{distinct nodes, $d=2$}
\addplot[ochre,only marks,mark=square*,mark size=1.4pt] coordinates {(1,7.67)(2,10.62)(3,15.01)(4,19.05)(5,21.96)(6,25.15)(7,28.68)(8,32.25)(9,35.61)};
\addlegendentry{distinct nodes, $d=3$}
\addplot[ink,dashed,thick,domain=0:41,samples=2] {130.9};
\addplot[ochre,dashed,thick,domain=0:41,samples=2] {560.2};
\end{axis}
\end{tikzpicture}
\caption{Requests (lines) and distinct nodes (markers) for $R_N$, each divided by $NL(N)^{d-1}$, for $\lambda=2$, $\tau=\eta=0$, $r=1$. Dashed lines show the reference values for normalized requests, rounded to $130.9$ for $d=2$ and $560.2$ for $d=3$.}\label{fig:nodes}
\end{figure}

Figure~\ref{fig:nodes} compares two ways of counting samples for $\lambda=2$, $\tau=\eta=0$ and $r=1$.
A \emph{request} counts a node once per rectangle that uses it. We count requests exactly by grouping the rectangles by level.
For the number of \emph{distinct nodes}, we list the nodes and round coordinates to the nearest multiple of $10^{-9}$ before merging duplicates. In dimension two, exact enumeration gives the same counts at $N=16$ and $N=64$.
For $d=2$ the ratio of requests to distinct nodes stays between $1.81$ and $1.84$ at the sampled powers of two from $32$ to $4096$ (rounded to two decimals).
For $d=3$ it rises from $2.13$ at $N=16$ to $2.61$ at $N=512$ and is still increasing at the last data point.

The dashed lines concern requests alone. To see how we compute them, let $s_d(m)$ be the number of nodes in a single level-$m$ grid. By the nested grid count in Section~\ref{sec:grid},
\[
 s_d(m)=\sum_{|\ell|_1\le m}\prod_{i=1}^d b_{\ell_i},
 \qquad b_0=2,\qquad b_a=2^{a-1}\quad(a\ge1).
\]
Put $y=2^{-4/3}$. By~\eqref{eq:alg}, level $m\ge1$ corresponds to $Ny^m\le P_J<Ny^{m-1}$.
For the numerical comparison we approximate the number of labels with $P_J<X$ by the leading term $2^d X(\log X)^{d-1}/(d-1)!$ of the hyperbolic cross count.
The factor $2^d$ accounts for signs. At the two endpoints of the level interval the leading coefficients on the scale $NL(N)^{d-1}$ are $2^{d}y^m/(d-1)!$ and $2^{d}y^{m-1}/(d-1)!$.
We take their difference, weight it by the local node count and sum over the levels used in the computation of the reference lines,
\[
 \frac{2^d}{(d-1)!}\sum_{m=1}^{299}s_d(m)(y^{m-1}-y^m).
\]
Level zero corresponds to the single boundary $P_J=N$ and has no interval of positive length in this approximation.
The resulting reference values describe the scale of the request counts. The budget bound~\eqref{eq:cost} uses only the two-sided estimate~\eqref{eq:count}.

\subsection{Meeting a prescribed budget}\label{sec:budget}

For sufficiently large $n$ take $N=\lfloor\varepsilon n/L(n)^{d-1}\rfloor$ with a sufficiently small fixed $\varepsilon>0$. Then the number of samples is at most $n$, $L(N)\asymp L(n)$ and
\[
 e(R_N)\lesssim n^{-\alpha}L(n)^{(d-1)(\alpha+\delta)}
 =n^{-\alpha}L(n)^{(d-1)\beta}.
\]
For bounded $n$ use the zero operator. Its error is finite by the same estimate with $b_J=P_J^{-\beta}$ for all $J$.

\section{Matching lower bound}\label{sec:lower}

Fix any $n$ nodes. Consider the pairwise disjoint open rectangles
\[
 G_J=\prod_i(t_{j_i},t_{j_i+1}),\qquad j_i\ge1,\qquad P_J\le Y .
\]
Take $Y=K_0 n/L(n)^{d-1}$ with a sufficiently large fixed $K_0$. For large $n$ there are at least $2n$ such rectangles by the lower bound for labels with $j_i\ge1$ in Section~\ref{sec:sum}, since $L(Y)\asymp L(n)$. Each node lies in at most one of these open rectangles. Choose $n$ rectangles containing no nodes and denote their index set by $\mathcal E$. Let $z_i=t_{j_i+1}-t_{j_i}\asymp(1+j_i)^{-\theta}$ and let $w_J$ be the weight at the centre of $G_J$. Throughout $G_J$ we have $w\asymp w_J$.

Choose a nonzero $\psi\in C_c^\infty((0,1)^d)$ and extend it by zero. Set
\[
 f_J(x)=c_1 w_J^{-1}\prod_i z_i^{r-1/p}
  \,\psi\left(\frac{x_1-t_{j_1}}{z_1},\ldots,
              \frac{x_d-t_{j_d}}{z_d}\right).
\]
A change of variables gives, for each $0\le m\le r$,
\[
 \|w\partial^m f_J\|_p\lesssim c_1\prod_i z_i^{r-m_i},\qquad
 \|wf_J\|_q\gtrsim c_1\prod_i z_i^{r+\delta}
       \gtrsim c_1Y^{-\beta}.
\]
The side lengths are uniformly bounded above, so we can choose $c_1>0$ once and for all so that $\|f_J\|_V\le1$ for every $J$. For $f=n^{-1/p}\sum_{J\in\mathcal E}f_J$ disjointness of the supports gives
\[
 \|f\|_V^p=n^{-1}\sum_{J\in\mathcal E}\|f_J\|_V^p\le1,\qquad
 \|wf\|_q=n^{-1/p}\left(\sum_{J\in\mathcal E}\|wf_J\|_q^q\right)^{1/q}
 \gtrsim n^\delta Y^{-\beta}.
\]
All nodes lie outside the supports, so $f$ vanishes at every node. Hence $Sf=0$ and the error on this function equals its norm. Substituting $Y$ gives a lower bound of order $n^{-\alpha}L(n)^{(d-1)\beta}$. For the remaining $n$ we use the monotonicity of $\rho_n$.

If we require derivatives on all of $\R^d$, restriction to $\Omega$ preserves the norm, and the functions $f_J$ constructed above are smooth on $\R^d$. Both bounds therefore carry over to this class. This proves~\eqref{eq:result} in Theorem~\ref{th:freud}.

\section{Gaussian measure and first mixed derivatives}\label{sec:gaussian}

Let $\sigma_n$ be the optimal linear recovery error on the ball in Theorem~\ref{th:gauss} when $n$ arbitrary continuous linear functionals are available. Corollary~3.6, equation~(3.25) in arXiv:2207.01155v3 of~\cite{DN}, gives
\[
 \sigma_n\asymp n^{-1/2}L(n)^{(d-1)/2}.
\]
By the local estimate in Section~\ref{sec:local}, evaluation at any fixed point is such a functional. Thus $\sigma_n\le\rho_n$. The conjecture asserts that one can replace arbitrary functionals by the same number of point evaluations without losing the order of accuracy.

The approach used in~\cite{DN} for higher smoothness bounds the error in terms of a tail sum of squared linear widths and requires this sum to be finite. At smoothness one, however, for every fixed $n_0\ge2$ we have
\[
 \sum_{n=n_0}^{\infty}\sigma_n^2
 \asymp \sum_{n=n_0}^{\infty}\frac{L(n)^{d-1}}{n}=\infty .
\]
Divergence rules out a finite bound by this argument. In itself it says nothing about a possible loss of accuracy when passing to point evaluations.

The direct construction in Section~\ref{sec:grid} gives $\rho_n\asymp\sigma_n$. For $\delta=0$ summing the local errors introduces no logarithmic power. Before converting to the sample count, the upper bound is $CN^{-1/2}$. The logarithm enters only through the rectangle count~\eqref{eq:count}.

For a numerical example in $d=2$ take
\[
 f_1(x)=\cos(x_1+x_2),\qquad f_2(x)=g(x_1)g(x_2),\qquad
 g(t)=e^{t^2/4}(1+t^2)^{-4/5}.
\]
The function $f_2$ belongs to the space in Theorem~\ref{th:gauss} because $|g'(t)|^2e^{-t^2/2}$ decays like $|t|^{-6/5}$ and is integrable. Using $3/4$ in place of $4/5$ would destroy weighted square integrability of the derivative. Thus $f_2$ grows nearly as fast as the class permits.

Let $U$ be the union of the supports of the retained $\Phi_J$. On $U$ we subdivide at the interpolation knots and apply a four-point Gauss--Legendre rule in each coordinate on each resulting rectangle, including the Gaussian density in the integrand.
Since $R_N f=0$ outside $U$, we compute the contribution from the complement as
\[
 \int_{\R^2\setminus U}|f-R_N f|^2\,d\gamma_2
 =\|f\|_{L_2(\gamma_2)}^2-\int_U |f|^2\,d\gamma_2 .
\]
At $N=64$ replacing four points by seven in each coordinate changed the computed errors for both functions by less than $10^{-8}$ in relative terms.

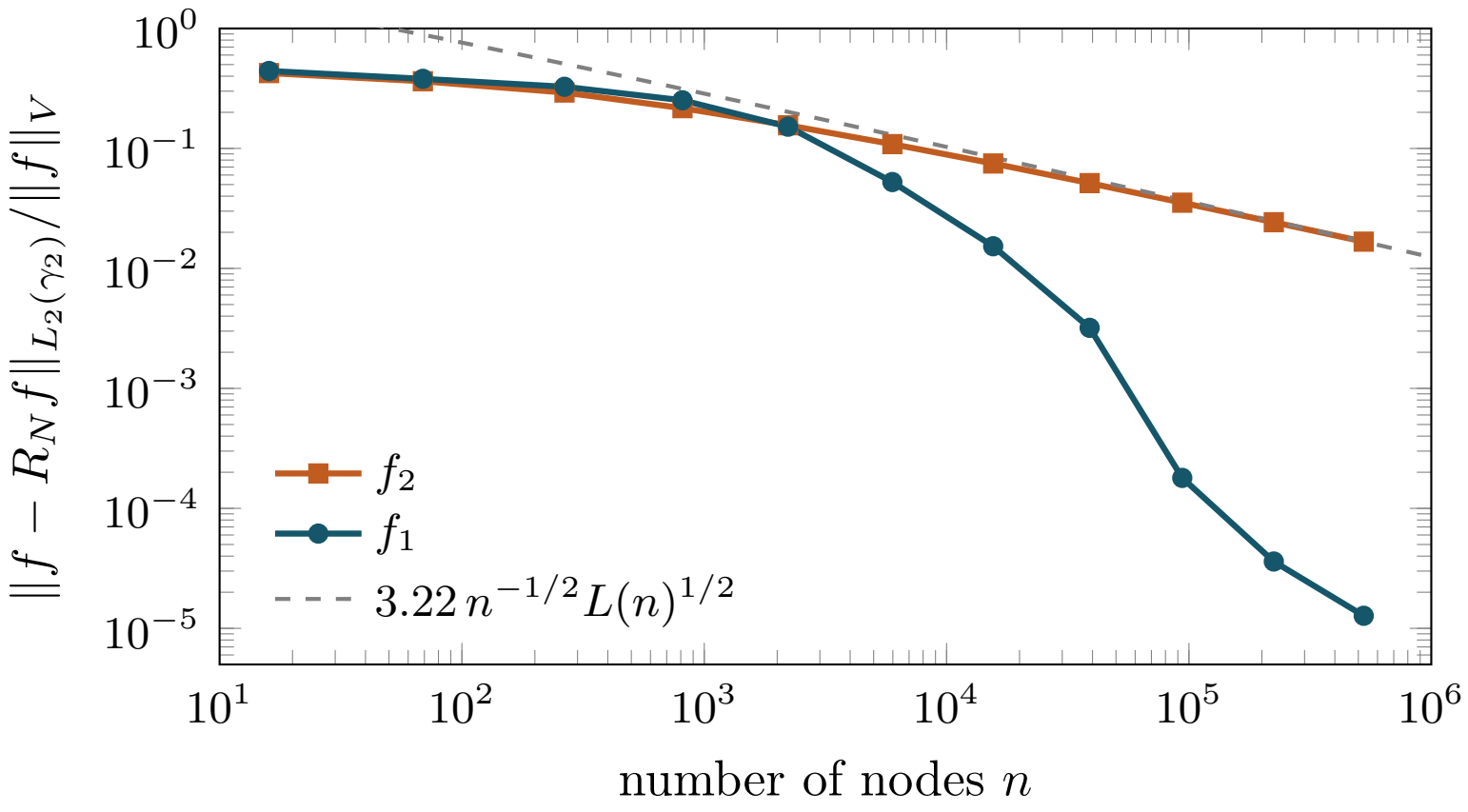
\begin{figure}[htbp]
\centering
\begin{tikzpicture}
\begin{loglogaxis}[width=10cm,height=6cm,
 xmin=10,xmax=1e6,ymin=5e-6,ymax=1,
 xlabel={number of nodes $n$},ylabel={$\|f-R_Nf\|_{L_2(\gamma_2)}/\|f\|_V$},
 legend pos=south west,legend cell align=left,
 legend style={font=\footnotesize,draw=none,fill=none},
 tick label style={font=\footnotesize},label style={font=\small}]
\addplot[ochre,very thick,mark=square*,mark size=1.4pt] coordinates {(16,0.4248)(69,0.3631)(265,0.2924)(813,0.2166)(2217,0.1559)(5973,0.1086)(15569,0.07491)(38929,0.05138)(93841,0.03530)(223961,0.02427)(526285,0.01671)};
\addlegendentry{$f_2$}
\addplot[ink,very thick,mark=*,mark size=1.4pt] coordinates {(16,0.4423)(69,0.3802)(265,0.3265)(813,0.2519)(2217,0.1518)(5973,0.05245)(15569,0.01530)(38929,0.003197)(93841,1.794e-4)(223961,3.607e-5)(526285,1.273e-5)};
\addlegendentry{$f_1$}
\addplot[gray,thick,dashed,domain=10:1e6,samples=60] {3.22*x^(-0.5)*sqrt(ln(2.718281828*x))};
\addlegendentry{$3.22\,n^{-1/2}L(n)^{1/2}$}
\end{loglogaxis}
\end{tikzpicture}
\caption{Error of $R_N$ in Theorem~\ref{th:gauss} for $d=2$ and $N=2,4,\ldots,2048$, plotted against the number $n$ of distinct nodes. The norm $\|f\|_V$ is that of Theorem~\ref{th:gauss}. The dashed curve has order~\eqref{eq:gauss} and is scaled to match the last point for $f_2$.}\label{fig:error}
\end{figure}

For comparison with the unit ball we plot $\|f-R_N f\|_{L_2(\gamma_2)}/\|f\|_V$, where $\|\cdot\|_V$ is the mixed Sobolev norm in Theorem~\ref{th:gauss}.
For $f_2$ this normalized error multiplied by $N^{1/2}$ is $0.87$ at $N=64$ and $0.76$ at $N=2048$, consistent with the upper bound $CN^{-1/2}$. For the smooth bounded function $f_1$ the error decreases much faster (Figure~\ref{fig:error}).
These computations illustrate~\eqref{eq:cost}. The normalized error on a single function gives only a lower bound on the worst-case error over the unit ball, and at these values of $n$ the data cannot distinguish $L(n)^{1/2}$ from a constant.

\section{Examples of weights and scope of the result}\label{sec:examples}

\subsection{Varying the exponent in the exponential factor}

Fix $d=2$, $r=1$, $p=4$, $q=2$. Then
$\alpha=1-5/(4\lambda)$, $\beta=5(1-1/\lambda)/4$.
The table below lists the univariate factors. In each row $w(x)=v(x_1)v(x_2)$, and the last column gives the order of $\rho_n$.

\begin{center}
\renewcommand{\arraystretch}{1.35}
\begin{tabular}{lccc}
\toprule
$v(t)$ & $\alpha$ & $\beta$ & Order of the error\\
\midrule
$\exp(-|t|^{3/2})$ & $1/6$ & $5/12$ & $n^{-1/6}L(n)^{5/12}$\\
$\exp(-t^2/4)$ & $3/8$ & $5/8$ & $n^{-3/8}L(n)^{5/8}$\\
$\exp(-t^4)$ & $11/16$ & $15/16$ & $n^{-11/16}L(n)^{15/16}$\\
$|t|(1+|t|)^2\exp(-t^2)$ & $3/8$ & $5/8$ & $n^{-3/8}L(n)^{5/8}$\\
\bottomrule
\end{tabular}
\end{center}

The first row has a noninteger exponent in the exponential factor. Constructing the grid requires only control of the variation of $|t|^\lambda$ between consecutive vertices. No orthogonal polynomial expansion is needed. Comparing the second and fourth rows shows that for fixed $\lambda$ the parameters $A,\tau,\eta,b$ affect only the constants and the admissible nodes. The powers of $n$ and $L(n)$ remain unchanged. In the fourth row $\eta=2$ lies outside Condition~A of Section~\ref{sec:main}.

\subsection{Removing the coordinate axes}

For the last weight the function $f(x)=\operatorname{sgn}(x_1)$ is constant on each component of $\Omega$. Hence all its weak derivatives of positive order on $\Omega$ vanish and $\|wf\|_4<\infty$. On the whole plane the derivative $\partial_1 f$ is given by $\langle\partial_1 f,\phi\rangle=2\int_{\R}\phi(0,t)\,dt$ and cannot be represented by a locally integrable function. Thus requiring derivatives on $\R^d$ restricts the class, yet the order~\eqref{eq:result} is the same for both classes (end of Section~\ref{sec:lower}).

\subsection{Limits of the argument}

For $r=1$, $p=4$ and $q=2$ the condition $\alpha>0$ is equivalent to $\lambda>5/4$. At $\lambda=5/4$ the geometric decay $2^{-\kappa\alpha}$ disappears from the estimate for the discarded layers. Thus the argument does not justify substituting $\alpha=0$ into the conclusion of Theorem~\ref{th:freud}.

\section*{Research methodology, AI use and formal verification}

\textbf{Research Methodology and AI Use.} This research was conducted within LemmaTrace, a human-directed, model-agnostic framework developed by the author for systematic and auditable AI-assisted mathematical research. Generative AI models were used for literature search, novelty assessment, mathematical investigation, exploration of potential applications, and manuscript preparation, including translation into English.

\textbf{Formal Verification.} The main theorems were formalized and machine-checked in Lean~4 using Mathlib. The ancillary files include the proofs of Theorems~\ref{th:freud} and~\ref{th:gauss}, a theorem index (\texttt{THEOREMS.md}) and instructions for reproducing the checks (\texttt{README.md}) with Lean~4.24.0 and Mathlib~v4.24.0.

\end{document}